\documentclass[11pt]{article}
\usepackage[T1]{fontenc}
\usepackage{lmodern,microtype,amsmath,amssymb,amsthm,mathtools}
\usepackage[margin=1in,headheight=14pt]{geometry}
\usepackage{xcolor,booktabs}
\definecolor{ink}{RGB}{24,57,99}
\usepackage[colorlinks=true,linkcolor=ink,citecolor=ink,urlcolor=ink]{hyperref}
\hypersetup{pdftitle={Tail asymptotics of the Tracy-Widom beta distribution to all orders}}
\newtheorem{theorem}{Theorem}[section]
\newtheorem{proposition}[theorem]{Proposition}
\newtheorem{lemma}[theorem]{Lemma}
\newtheorem{corollary}[theorem]{Corollary}
\theoremstyle{remark}
\newtheorem{remark}[theorem]{Remark}
\numberwithin{equation}{section}
\DeclareMathOperator{\Var}{Var}

\DeclareMathOperator{\Res}{Res}
\newcommand{\R}{\mathbb R}
\newcommand{\Q}{\mathbb Q}
\newcommand{\E}{\mathbb E}
\newcommand{\PP}{\mathbb P}
\newcommand{\LL}{\mathcal L}
\newcommand{\dd}{\,\mathrm d}
\newcommand{\eps}{\varepsilon}
\newcommand{\TT}{\mathcal T_m}
\newcommand{\DD}{\mathcal D_m}
\newcommand{\mm}{\mathcal M}
\hypersetup{bookmarksdepth=2}
\title{Tail asymptotics of the Tracy--Widom $\beta$ distribution to all orders}
\author{Xiuqing Duan\\[3pt]
  {\normalsize Division of Mathematical Sciences,
   Nanyang Technological University, Singapore}\\
  {\normalsize\href{mailto:xiuqing.duan@ntu.edu.sg}{\texttt{xiuqing.duan@ntu.edu.sg}}}}
\date{}
\makeatletter
\renewcommand*\l@section{\@dottedtocline{1}{0em}{2.1em}}
\renewcommand{\@maketitle}{%
  \begin{center}
  {\LARGE\@title\par}
  \ifx\@author\@empty\else\medskip{\large\@author\par}\fi
  \medskip{\small\@date\par}
  \end{center}}
\makeatother
\begin{document}
\maketitle
\begin{abstract}
The Tracy--Widom $\beta$ distribution $F_\beta$ is the limiting law
of the centered and scaled largest eigenvalue of the Gaussian
$\beta$-ensemble. For every fixed
real $\beta>0$ we expand $\log F_\beta(-r)$ and
$\log(1-F_\beta(r))$ as $r\to\infty$. After the explicit leading
terms and constants, both expansions proceed in powers of $r^{-3/2}$,
with an error bound at every fixed order. This proves the two tail
conjectures stated by Its and Prokhorov. We identify the higher
coefficients with the polynomials predicted by Borot, Eynard,
Majumdar and Nadal on the left and by Borot and Nadal on the right.
On the left we obtain a finite-$N$ expansion uniform up to a moving
wall near the spectral edge. On the right we construct approximate
solutions of the backward equation for the Riccati diffusion and
control the relative error in its explosion probability. An integral
identity for even $\beta$ and a polynomial argument identify the
right coefficients for all $\beta>0$.
\end{abstract}
\begin{quote}\small
\end{quote}
\begingroup\small
\tableofcontents
\endgroup

\section{Introduction}\label{sec:introduction}
Let $\beta>0$. The Gaussian $\beta$-ensemble consists of $N$ points on
the real line with joint density
\begin{equation}\label{eq:ensemble}
 \frac{1}{Z_{N,\beta}}
 \exp\!\left(-\frac{\beta N}{4}\sum_{i=1}^N\lambda_i^2\right)
 \prod_{i<j}|\lambda_i-\lambda_j|^\beta .
\end{equation}
By Ram\'irez, Rider and Vir\'ag \cite[Theorem 1.1]{RRV},
$N^{2/3}(\lambda_{\max}-2)$ converges in law. The limit is the
Tracy--Widom $\beta$ distribution, and $F_\beta$ denotes its
distribution function. The values $\beta=1,2,4$ give the Tracy--Widom
laws of the three classical symmetry classes.
The same edge law occurs after suitable rescaling for much wider
classes of potentials, including regular one-cut potentials for
$\beta\ge1$ under the hypotheses of Bourgade, Erd\H os and Yau
\cite[Theorem 2.1]{BEY}, and uniformly convex polynomial potentials for
$\beta>0$ as in Krishnapur, Rider and Vir\'ag \cite[Theorem 1]{KRV}.

How small are $F_\beta(-r)$ and $1-F_\beta(r)$ when $r$ is large?

The two events constrain different parts of the spectrum. To move the
largest particle to the left of a wall, all particles above the wall
must move. To exceed a high level on the right, one particle suffices.
The distinction is already visible in the logarithmic rates proved by
Ram\'irez, Rider and Vir\'ag \cite[Theorems 1.1 and 1.3]{RRV},
\[
 \log F_\beta(-r)\sim-\frac{\beta}{24}r^3,\qquad
 \log(1-F_\beta(r))\sim-\frac{2\beta}{3}r^{3/2}.
\]
These rates leave open the multiplicative constants. On the left
the next term in the logarithm already multiplies the probability
by $\exp(\sqrt2(\beta/2-1)r^{3/2}/3)$. We determine both constants, 
predicted in \cite{BEMN,BN} and conjectured in \cite[Conjectures 1.1 and 1.2]{IP}, and prove the full expansions.

\subsection{Main results}

Put $b=\beta/2$, $\xi=1-b^{-1}$,
$\alpha_\beta=\sqrt2(b-1)/3$ and
$\kappa_\beta=(b+b^{-1}-3)/8$. With $\gamma_{\rm E}$ denoting Euler's
constant and $\zeta$ the Riemann zeta function, set
\begin{align}
 \chi_\beta={}& b\bigl(\tfrac1{12}-\zeta'(-1)\bigr)
 +\frac{\gamma_{\rm E}}{12b}-\frac14\log(2\pi)-\frac12\log b
 +\Bigl[\frac{17}{8}-\frac{25}{24}(b+b^{-1})\Bigr]\log2 \notag\\
 &+\int_0^\infty\frac{t/(e^t-1)-1+t/2-t^2/12}{t^2(e^{bt}-1)}\,dt ,
 \qquad C_\beta=\frac{\Gamma(b)}{2\pi(4\beta)^b}.\label{eq:chi}
\end{align}
For $r>0$ define
\begin{align*}
 H_\beta(r)&=-\frac{\beta}{24}r^3+\alpha_\beta r^{3/2}
                 +\kappa_\beta\log r+\chi_\beta,&
 Q_\beta(r)&=C_\beta r^{-3\beta/4}e^{-2\beta r^{3/2}/3},\\
 A_\beta^-(r)&=e^{-H_\beta(r)}F_\beta(-r),&
 A_\beta^+(r)&=\frac{1-F_\beta(r)}{Q_\beta(r)}.
\end{align*}

\begin{theorem}[Two tail expansions]\label{thm:tails}
For every fixed real $\beta>0$ there are unique sequences
$(d_j^-(\beta))_{j\ge1}$ and $(d_j^+(\beta))_{j\ge1}$ with the following
property. For every integer $M\ge0$ there are constants
$K_{\beta,M},r_{\beta,M}>1$ such that, for both signs and all
$r\ge r_{\beta,M}$,
\begin{equation}\label{eq:main}
 \left|\log A_\beta^\pm(r)-\sum_{j=1}^M d_j^\pm(\beta)r^{-3j/2}\right|
       \le K_{\beta,M}r^{-3(M+1)/2}.
\end{equation}
In particular,
\begin{equation}\label{eq:first}
 d_1^-=\frac{\sqrt2}{192}\xi(31-54b\xi^2),\qquad
 d_1^+=\frac{-39\beta^2+18\beta-20}{48\beta}.
\end{equation}
\end{theorem}

Finite Taylor expansion of the exponential gives
$A_\beta^\pm(r)=\sum_{j=0}^M e_j^\pm r^{-3j/2}
+O_{\beta,M}(r^{-3(M+1)/2})$, where
\begin{equation}\label{eq:exponentiate}
 e_0^\pm=1,\qquad n e_n^\pm=\sum_{j=1}^n j d_j^\pm e_{n-j}^\pm .
\end{equation}
The recursion follows by logarithmic differentiation of formal series.
We keep $M$ and $\beta$ fixed as $r\to\infty$. We make no claim of
local uniformity in $\beta$. The error bound in \eqref{eq:main}
alone does not justify an expansion for $F_\beta'$ by differentiation.

\paragraph{Examples and scaling.}
At $\beta=6$,
\[
 A_6^-(r)=1-\frac{41\sqrt2}{288}r^{-3/2}+O(r^{-3}),\qquad
 A_6^+(r)=1-\frac{329}{72}r^{-3/2}+O(r^{-3}).
\]

At $\beta=1,2,4$, respectively, the pairs $(d_1^-,d_1^+)$ are
\[
 \left(-\frac{\sqrt2}{48},-\frac{41}{48}\right),\qquad
 \left(0,-\frac{35}{24}\right),\qquad
 \left(\frac{\sqrt2}{96},-\frac{143}{48}\right).
\]
In the symplectic case our normalization gives
$F_4(r)=F_4^{\rm BBD}(2^{2/3}r)$, where $F_4^{\rm BBD}$ denotes the
function in \cite[(1)--(2)]{BBD}. See \cite[Corollary 1.10, (1.20)]{BV}.

\begin{theorem}[Identification of the coefficients]\label{thm:polynomial}
For each $j\ge1$ let $L_j$ be defined by \eqref{eq:left-poly}
using the moment recursion \eqref{eq:recurrence} and Taylor rules
\eqref{eq:jets}. Let $R_j$ be defined by the loop equations
\eqref{eq:bn-formal} with the branch at infinity and the successive
coefficient extractions \eqref{eq:bn-density-extraction}--\eqref{eq:bn-density-tail}.
These finite procedures give the polynomials of the formal expansions
in Borot and Nadal \cite[\S1.4 and Proposition 1.1]{BN}.
For every $\beta>0$,
\begin{equation}\label{eq:identification}
 d_j^-(\beta)=\frac{b\,L_j(1/b)}{3j\,2^{7j/2+2}},\qquad
 d_j^+(\beta)=b\,R_j(1/b).
\end{equation}
The $L_j$ belong to $\mathbb Z[X]$, have degree $j+2$ and satisfy
\begin{equation}\label{eq:reciprocal}
 L_j(X)=(-1)^jX^{j+2}L_j(1/X).
\end{equation}
The right polynomials belong to $\Q[X]$ and have degree at most $j+1$.
\end{theorem}

For example,
\begin{align*}
 L_1(X)&=-54+193X-193X^2+54X^3,&
 R_1(X)&=(-39+9X-5X^2)/24 .
\end{align*}
We give the first four polynomials on each side in
Sections~\ref{sec:coeff} and~\ref{sec:bnbridge}.

The duality $\beta\leftrightarrow4/\beta$ of the left tail was observed formally in
\cite[(6-2)]{BEMN} and \cite[(1-24)]{BN}. Equation~\eqref{eq:reciprocal}
gives $d_j^-(4/\beta)=(-b)^j d_j^-(\beta)$, so all odd left
coefficients vanish for $\beta=2$. Corollary~\ref{cor:duality}
below includes the normalization constant and specifies the rescaling.

\subsection{Background and scope}

Tracy and Widom \cite{TW2,TW14} expressed the classical distributions
in terms of a Painlev\'e II solution, from which the tail expansions
can be computed.
The left constant for the Airy kernel determinant was proved by
Deift, Its and Krasovsky \cite[Theorem 1]{DIK}. Baik, Buckingham
and DiFranco \cite[Corollary 1.3]{BBD} obtained the corresponding
orthogonal and symplectic constants. For general $\beta$, Dumaz
and Vir\'ag \cite[Theorem 1]{DV} identified the power $r^{-3\beta/4}$
in the right tail up to a factor $\exp[O_\beta(\sqrt{\log r})]$.
For a related use of diffusions to estimate large gaps in the bulk
see Valk\'o and Vir\'ag \cite{VV}. At finite $N$, Ledoux and Rider
\cite{LR} obtained small-deviation bounds for the Hermite and
Laguerre ensembles. Baslingker, Basu, Bhattacharjee and Krishnapur
\cite{BBBK} proved moderate-deviation estimates with sharp constants
in the exponential rates in their respective ranges.

Borot, Eynard, Majumdar and Nadal \cite[\S\S5--6]{BEMN} predicted the
left expansion by placing a wall at $a<2$ and studying the singularities
of the free energy as $a\uparrow2$. Their parameter $\beta$ is our $b$,
and their Gaussian edge variable is $\eta=r/2$. Borot and Nadal
\cite[Proposition 1.1]{BN} obtained the right expansion by studying an
eigenvalue outside the support. Both calculations proceed by taking
an edge limit of a formal large-$N$ expansion. To transfer them to probabilities one needs error estimates as
the observation point approaches the edge.
The one-cut expansion of 
Borot and Guionnet \cite[Hypothesis 4.4 and the discussion following it]{BG} assumes off-criticality, 
but at the moving wall the coefficient of the inverse square root in the density tends to zero.

The case $M=0$ of Theorem~\ref{thm:tails} proves Conjectures 1.1 and 1.2
of Its and Prokhorov \cite[(1.5)--(1.7)]{IP}. Their particles are
$\sqrt{N/2}\,\lambda_i$, so the point
$\sqrt{2N}+r/(\sqrt2 N^{1/6})$ is $2+rN^{-2/3}$ in \eqref{eq:ensemble}.
We do not address
the reconstruction of the exponentially small term from the particular
Calogero--Painlev\'e solution discussed in \cite[after (1.33) and Appendix F]{IP}.
For even $\beta$, Forrester \cite[(5.14)--(5.16)]{F} derived the leading
right-tail expression from the soft-edge density.

For $\beta=2n$, $n\ge3$, Wang and Xu \cite[Theorem 1.3]{WX}
proved both leading formulas, including the constants, by a
matrix Painlev\'e II method. Their estimates
\cite[\S4]{WX} also give the right-tail expansion to any fixed order
and a route to further terms on the left. Here we treat all real $\beta>0$
and identify the coefficient polynomials for both tails.

\subsection{Proof strategy}

The local law in Section~\ref{sec:edge} controls particle counts
before conditioning and gives convergence of mean measures.
The two proofs then proceed separately. For the left tail,
Theorem~\ref{prop:integral} gives a finite-$N$ expansion uniform
over walls $a<2$ satisfying $N\ge N_0$ and $N(2-a)^{3/2}\ge C$,
where $N_0$ and $C$ depend only on $\beta$. This includes both
fixed walls and walls approaching the edge. For the right tail we
work directly with the limiting law and use finite-$N$ identities
to identify the coefficients.

\paragraph{The left tail.}
Write $P_N(a)=\PP(\lambda_{\max}\le a)$. We estimate its logarithmic
derivative in the whole range needed to integrate from $-\infty$ to
$2-rN^{-2/3}$. The constrained equilibrium resolvent gives a point
$c>a$ at which the linear part of the loop equation vanishes.
In Section~\ref{sec:ward} we evaluate the equation at $c$ to determine
the wall derivative. Subtracting this equation from the equation at
$z$ eliminates the unknown first moment.

Following the use of ordinary moments in \cite[Appendix A]{BMP}, we
keep products of centered resolvents. On disks of radius proportional
to $m=c-a$, the equations become linear in these moments. Passing from
$k$ to $k+1$ arguments gains a factor $(Nm^{3/2})^{-1}$. This gives
a finite induction in Section~\ref{sec:iterate} once all fixed moments
are bounded. The main estimate is Proposition~\ref{prop:moments}
in Section~\ref{sec:conditioning}.
Conditioning can multiply an exceptional probability by
$\exp[O(N^2(2-a)^3)]$. We offset this loss by controlling counts
a little farther from the wall and using the interaction part of the
Hessian to estimate fluctuations nearer the wall. A Laguerre integral
fixes the additive constant in $\log P_N$. Sections~\ref{sec:normalization} and~\ref{sec:coeff} give the limit
and the coefficient calculation. Appendix~\ref{app:degree} proves
integrality and exact degree by tracking powers of two.

\paragraph{The right tail.}
Section~\ref{prob:section} reduces the question to estimating an
explosion probability for a Riccati diffusion. Its drift vanishes
at two moving points. A local approximation near either point leaves
a multiplicative constant undetermined. Sections~\ref{ker:section} and~\ref{sec:inner} connect the two local
solutions by rational transport equations. The residues at the two
poles sum to zero, so it suffices to cancel one of them. The same
condition identifies the
regular parts of the local expansions. This step explains why the
local powers of $r^{-3/4}$ leave only powers of $r^{-3/2}$ in the
limit as the initial value $w$ tends to $+\infty$.

For an exponentially rare event, the error in the backward equation
must be small relative to the approximate probability. We carry the
construction far enough that this relative error is integrable over
the entire lifetime. In Section~\ref{sec:finite} a stopped martingale
then gives Theorem~\ref{thm:tails} on the right. To identify the
coefficients in Section~\ref{sec:bnbridge}, we use the same exact integral for even $\beta$ in two regimes.
The leading pole of each exterior coefficient and the corresponding
soft-edge coefficient involve the same Gaussian cumulant. A degree
bound obtained independently of the comparison extends the identity
to every $\beta>0$.

\paragraph{Notation.}
The following conventions distinguish the parameters used in the
two arguments.
\begin{center}\small
\begin{tabular}{@{}ll@{}}
\toprule
Symbols & Meaning\\
\midrule
$b=\beta/2$, $X=1/b$, $\xi=1-X$ & ensemble and polynomial parameters\\
$d_j^\pm$, $e_j^\pm$ & logarithmic and ordinary coefficients\\
$a,c,m=c-a$, $h=(Nm^{3/2})^{-1}$ & wall, resolvent center, distance and expansion parameter\\
$\mm_k$, $M_{k,j}$, $V_j$ & moments, their coefficients and the wall derivative terms\\
$s,w,h(s,w)$ & threshold, initial value and explosion probability\\
$\delta=s^{-3/4}$, $\eps=\delta^2$ & inner and outer expansion parameters\\
$D_j$, $R_j$ & polynomials for the intensity and the tail\\
\bottomrule
\end{tabular}
\end{center}
In the wall calculation $B$ denotes the parameter $X$ when treated
as independent of $\xi$. In Section~\ref{sec:bnbridge} the parameter
$a$ is an exterior particle position and $\alpha$ solves $a=\alpha+1/\alpha$.

Throughout, estimates may depend on $\beta$ and on fixed orders of
expansion, moments and derivatives. We use $f\lesssim g$ for
$|f|\le Cg$ with the indicated dependencies. Equation and theorem
numbers in citations refer to the preprint versions listed in the
bibliography when these are given.
\space%

\section{Estimates at the spectral edge}\label{sec:edge}
A local law for the unconstrained ensemble has two uses below.
It controls particle counts before we impose a wall on the left.
On the right it lets us deduce convergence of mean measures from
convergence of individual eigenvalues.

Order the particles in decreasing order and set
$s_{j,N}=N^{2/3}(\lambda_j-2)$. Multiplying the particles in
\eqref{eq:ensemble} by $\sqrt N$ gives the normalization of \cite[(1.1)]{RRV}.
By \cite[Theorem 1.1]{RRV}, for each fixed $k$,
\[
 (s_{1,N},\ldots,s_{k,N})\ \Longrightarrow\
 (-\Lambda_0,\ldots,-\Lambda_{k-1}),
\]
where $\Lambda_0<\Lambda_1<\cdots$ are the Dirichlet eigenvalues of
the stochastic Airy operator $-\partial_x^2+x+(2/\sqrt\beta)B'(x)$ on
the positive half-line, with $B$ standard Brownian motion.
In particular $F_\beta$ is the distribution function of $-\Lambda_0$.

Let $\rho_{\rm sc}(x)=\sqrt{(4-x^2)_+}/(2\pi)$. We give a direct proof
of the Gaussian case of the local law of Bourgade, Mody and Pain
\cite[Theorem 1.1 and Remarks 1.3 and 2.2]{BMP}. The dependence on $p$
matters because Section~\ref{sec:conditioning} uses moment orders as
large as a constant times $N^2$.

\begin{lemma}[Gaussian local law]\label{lem:local}
For $N\ge1$, $p\ge1$, $0<y\le1$ and $|E|\le2+y$,
\begin{equation}\label{eq:local}
 \left\|\sum_i(\lambda_i-E-iy)^{-1}
     -N\int(x-E-iy)^{-1}\rho_{\rm sc}(x)\dd x\right\|_p
 \le C_b\sqrt p/y .
\end{equation}
Here $\|\cdot\|_p$ is the $L^p$ norm under \eqref{eq:ensemble} without
a wall, and $C_b$ depends only on $b$.
\end{lemma}
\begin{proof}
Take $z=E+iy$ and write
\[
 r_i=(\lambda_i-z)^{-1},\quad s_N=N^{-1}\sum_i r_i,\quad
 d=\sqrt{z^2-4},\quad m_{\rm sc}=(-z+d)/2,\quad
 Y=s_N^2+zs_N+1,
\]
where $\Im d>0$ and $m_{\rm sc}$ is the semicircle transform in
\eqref{eq:local}. In the stated range $\Im d\gtrsim |d|$.
If $\Re(d^2)>0$ then $|E|>2$ and
$\Re(d^2)\le4y\le|\Im(d^2)|$, and otherwise the claim is immediate.
Since $\Im s_N>0$, the distance from $s_N$ to the other root $(-z-d)/2$
is at least a constant times $|d|$. The triangle inequality and
factorization now give
\[
 |Y|\gtrsim |s_N-m_{\rm sc}|\bigl(|d|+|s_N-m_{\rm sc}|\bigr).
\]
For an integer $q\ge1$ set $P=Y^{q-1}\overline Y^{\,q}$. Integrating
the field $r_iP$ by parts and pairing $i,j$ gives
\[
 \E|Y|^{2q}
 =\frac{\xi}{N^2}\E\left[P\sum_i r_i^2\right]
   +\frac{1}{bN^2}\E\sum_i r_i\partial_iP .
\]
The collision flux vanishes since $r_i-r_j=O_y(|\lambda_i-\lambda_j|)$,
and the Gaussian controls infinity. Use
$\partial_iY=-(2s_N+z)r_i^2/N$ and
$N^{-1}\sum_i|r_i|^k\le y^{1-k}\Im s_N$ for $k=2,3$.
Both $|2s_N+z|$ and $\Im s_N$ are bounded by a constant times
$|d|+|s_N-m_{\rm sc}|$. With $U=\|Y\|_{2q}$ and
$A=\|s_N-m_{\rm sc}\|_{2q}$, H\"older's inequality gives
\[
 U^{2q}\lesssim_b (Ny)^{-1}U^{2q-1}(|d|+A)
              +q(Ny)^{-2}U^{2q-2}(|d|+A)^2 .
\]
Divide by $U^{2q-2}$ when $U>0$ and solve the quadratic inequality
to get $U\lesssim_b\sqrt q (|d|+A)/(Ny)$. Factorization and
monotonicity of norms give $U\gtrsim |d|A+A^2$, hence
$A\lesssim_b\sqrt q/(Ny)$, also when $U=0$.
Take $q=\lceil p/2\rceil$ to obtain \eqref{eq:local}.
\end{proof}

A weighted difference of two Poisson kernels decays as $|u/y|^{-4}$,
which reduces the contribution from the interior of the spectrum. Set
\[
 \mathcal P_y(u)=\frac{3y^4}{(u^2+y^2)(u^2+4y^2)},\qquad
 D_y(E)=\sum_i \mathcal P_y(\lambda_i-E)-N\int \mathcal P_y(x-E)\rho_{\rm sc}(x)\dd x.
\]
\begin{lemma}[Localized count]\label{lem:filter}
For $N\ge1$, $0<2y\le1$, $|E|\le2+y$ and $v\ge1$,
\begin{equation}\label{eq:filter}
 \PP(|D_y(E)|>v)\le C e^{-c v^2}
\end{equation}
with positive constants depending only on $b$.
\end{lemma}
\begin{proof}
Take imaginary parts in \eqref{eq:local} at heights $y,2y$ with
coefficients $y,-y/2$ to obtain $\|D_y(E)\|_p\lesssim_b\sqrt p$.
For large $v$ choose $p$ a sufficiently small multiple of $v^2$ so
that $\|D_y(E)\|_p\le v/2$. Markov's inequality gives a probability
at most $2^{-p}$. Enlarging $C$ covers bounded $v$.
\end{proof}

\begin{lemma}[Convergence of mean measures]\label{lem:compact}
For every continuous compactly supported $f$,
\[
 \lim_{N\to\infty}\E\sum_{j=1}^N f(s_{j,N})
      =\E\sum_{j\ge0} f(-\Lambda_j).
\]
\end{lemma}
\begin{proof}
If the support is contained in $[-A,A]$, take $y=(1+A)N^{-2/3}$ and
$E=2$. The kernel is bounded below by $3/10$ for $|u|\le y$ and
its semicircle integral is $O(y^{3/2})$, by
$\rho_{\rm sc}(2+u)\le C\sqrt{|u|}$. Let $C_N$ count the points
in the support. For $N$ large enough that $2y\le1$, the bound on
$Ny^{3/2}$ and Lemma~\ref{lem:filter} give $\E C_N^2\lesssim_{A,b}1$.
For the finitely many remaining $N$ use $C_N\le N$.
If a point after rank $k$ contributes, $s_{k+1,N}\ge-A$. By
Cauchy--Schwarz and the closed-set inequality for weak convergence,
\[
 \limsup_{N\to\infty}\E\sum_{j>k}|f(s_{j,N})|
 \le \|f\|_\infty\sup_N\|C_N\|_2\,\PP(\Lambda_k\le A)^{1/2}.
\]
The last probability tends to zero by discreteness of the Airy
spectrum \cite[Proposition 3.5]{RRV}. Fixed-rank convergence and monotone
convergence for the positive and negative parts of $f$ finish the proof.
\end{proof}

\section{The left tail and the hard-wall equation}\label{sec:ward}
The wall enters the loop equation through a single unknown linear statistic.
We determine it by evaluating the equation at a zero of its linear
coefficient. The distance from this zero to the wall sets the scale for
all the estimates that follow.

For $a<2$ let $\PP_a$ be the law conditional on $\lambda_{\max}\le a$,
and write $\E_a$ for its expectation. Use the parameters
\[
 g=\frac{a+\sqrt{a^2+12}}6,\quad \ell=a-4g,\quad
 c=2g,\quad m=c-a=g^{-1}-g,\quad h=(Nm^{3/2})^{-1}.
\]
Thus $0<g<1$, $a=3g-g^{-1}$ and
$1/2\le -m'(a)=(1+g^2)/(1+3g^2)\le1$.
In particular $(2-a)/2\le m\le 2-a$.
For $\Re z>a$ set
\[
 Z(z)=\sum_i(z-\lambda_i)^{-1},\quad S(z)=Z(z)/N,\quad
 w(z)=\E_a S(z),\quad \sigma(z)=\sqrt{(z-a)(z-\ell)},
\]
where $\sigma>0$ for real $z>a$. Define
\[
 w_0(z)=\tfrac12\left(z-(z-c)\frac{\sigma(z)}{z-a}\right),
 \qquad \mu_0=-gm^2 .
\]
The function $w_0$ is the transform of the probability density
\[
 \frac{c-x}{2\pi}\sqrt{\frac{x-\ell}{a-x}},\qquad \ell<x<a .
\]
This is the constrained density of Dean and Majumdar
\cite[(47)--(48)]{DM} after reflection and rescaling, with their
lower wall at $-a/\sqrt2$ and their particle coordinate $-x/\sqrt2$.
The jump of $w_0$ across the cut gives this density, and
$g(m+g)=1$ gives $w_0(z)\sim 1/z$. Direct substitution yields
\[
 w_0^2-zw_0+1+\mu_0/(z-a)=0,\qquad
 2w_0-z=-(z-c)\sigma/(z-a).
\]

\subsection{Ward identity and scaling}
Write $\bar\lambda=N^{-1}\sum_i\lambda_i$, $\mu=\E_a \bar\lambda$.
Translation $\lambda_i=a-y_i$ to a fixed domain gives
$(\log P_N)'(a)=-bN^2\mu$ by Gaussian domination.
Work on the ordered chamber $\lambda_N<\cdots<\lambda_1<a$.
For a smooth bounded test function $D$ with bounded first derivatives,
integration by parts with $v_i(z)=(a-\lambda_i)/(z-\lambda_i)$ gives
\begin{equation}\label{eq:ibp}
 \E_a\!\left[D\left\{(z-a)(S^2-zS+1+\xi S'/N)+\bar\lambda\right\}\right]
 =\frac1{bN^2}\E_a\sum_i v_i(z)\,\partial_i D .
\end{equation}
To check the signs, write $v_i=1-(z-a)/(z-\lambda_i)$ and
$Z'=-\sum_i(z-\lambda_i)^{-2}$. The divergence, interaction and
confinement terms are
\begin{align*}
 \sum_i\partial_i v_i&=(z-a)Z',\\
 2b\sum_{i<j}\frac{v_i-v_j}{\lambda_i-\lambda_j}
   &=-b(z-a)(Z^2+Z'),\\
 -bN\sum_i\lambda_i v_i&=-bN^2\bar\lambda+bN(z-a)(zZ-N).
\end{align*}
Their sum divided by $-bN^2$ is the expression in braces in
\eqref{eq:ibp}. The normal component of the field vanishes at the wall.
With consecutive gaps cut off at $\epsilon$, the normal flux on each
collision face is
$O(\epsilon^{2b+1})$ on compact sets. Gaussian tails remove a spatial
cutoff. All the products used below satisfy the test hypotheses for
each fixed wall and choice of spectral variables.

Put $z=c+mx$, $|x|<1$, and define
\begin{align*}
 \mathcal R_m(x)&=\sigma(z)/\sqrt m=\sqrt{(1+x)(4g+m(1+x))},\\
 G_m(x)&=\frac{w_0(c+mx)-w_0(c)}{\sqrt m}
   =\frac x2\left(\sqrt m-\sqrt{m+\frac{4g}{1+x}}\right),\\
 Y(x)&=m[Z(c+mx)-Nw_0(c+mx)],\\
 \mm_k(x_1,\ldots,x_k)&=\E_a\prod_{i=1}^k Y(x_i),\qquad \mm_0=1 .
\end{align*}
Thus $S=w_0+\sqrt m\,hY$. The moments are symmetric and holomorphic
on the unit polydisk. Derivatives in spectral variables always hold
the wall fixed. Subtract the deterministic quadratic equation from
\eqref{eq:ibp} and multiply by $N/\sqrt m$. The expression in braces,
after this multiplication, becomes
\begin{equation}\label{eq:scaled}
 -x \mathcal R_m(x)Y(x)+(1+x)\{\xi G_m'(x)+h[Y(x)^2+\xi Y'(x)]\}
                 +\frac{N}{\sqrt m}(\bar\lambda-\mu_0).
\end{equation}
With $D=1$, evaluation at $x=0$ therefore gives
\begin{equation}\label{eq:logder}
 (\log P_N)'(a)
 =-bN^2\mu_0+(b-1)Nm w_0'(c)
     +\frac b m\big\{\mm_2(0,0)+\xi\mm_1'(0)\big\}.
\end{equation}

\subsection{Eliminating the first moment}
For functions of one distinguished variable define
\begin{align}
 (\TT f)(x)&=\frac{(1+x)f(x)-f(0)}{x \mathcal R_m(x)},\notag\\
 (\DD f)(x,y)&=\frac1{\mathcal R_m(x)}
 \frac1{2\pi i}\oint\frac{(1+u)f(u)}{u(u-x)(u-y)^2}\,du . \label{eq:ops}
\end{align}
Here and below contours are positively oriented circles about zero,
inside the disk of holomorphy and outside all displayed nodes.
At coinciding nodes the operators are defined by holomorphic continuation.
The contour integral is the divided difference of $(1+u)f(u)$
at $0,x,y,y$. In particular $\DD$ annihilates constants.
Write $B=1/b$, $\mathcal J_m=\TT G_m'$, $K_m=\DD G_m$.

Subtracting the equation at $x=0$ from that at $x$ removes
$\bar\lambda$. We call this subtraction the projection. The resulting
identity is linear in the family of ordinary moments.
Only the term on the diagonal of $\mm_{k+1}$ increases the number of
arguments, and it carries the small factor $h$.
\begin{proposition}[Projected loop equation]\label{prop:rec}
For $k\ge1$, let $I$ be the list of the $k-1$ arguments other than
$x$, called spectators, and $I_i$ the list with its $i$th entry
$y_i$ removed. Sums count labeled entries,
even at coincident values. Then
\begin{align}
 \mm_k(x,I)={}&\xi \mathcal J_m(x)\mm_{k-1}(I)
 + B\sum_{i}K_m(x,y_i)\mm_{k-2}(I_i)\notag\\
 &+h\,\TT\!\left[\mm_{k+1}(\cdot,\cdot,I)_{\rm diag}
                        +\xi\,\partial_1\mm_k(\cdot,I)\right](x)
 \notag\\[-1mm]
 &+hB\sum_i\left(\DD[\mm_{k-1}(\cdot,I_i)]\right)(x,y_i).
 \label{eq:raw}
\end{align}
The diagonal function in the second line is $u\mapsto\mm_{k+1}(u,u,I)$.
Empty sums are zero.
\end{proposition}
\begin{proof}
Use $D=\prod_{y\in I}Y(y)$ and subtract the identity at $x=0$
from the identity at $x$, eliminating the last term of \eqref{eq:scaled}.
For the derivative of a single factor at $y$, put $v=c+my$.
Its contribution on the right of the subtracted, scaled identity,
before multiplication by the other factors, is
\[
 \frac{m}{bN\sqrt m}\sum_i
 \frac{v_i(z)-v_i(c)}{(v-\lambda_i)^2}
 =-\frac{m^2 x}{bN\sqrt m}\sum_i
 \frac{a-\lambda_i}{(z-\lambda_i)(c-\lambda_i)(v-\lambda_i)^2}.
\]
For $f(u)=mZ(c+mu)$ the integral in \eqref{eq:ops} equals $m^3$
times the last sum. In fact the poles $(\lambda_i-c)/m\le-1$ are
outside the contour, their residues enter with the opposite sign,
and the integrand is $O(u^{-4})$ at infinity. Since
$f(u)=mNw_0(c)+h^{-1}G_m(u)+Y(u)$, moving this term to the other
side and dividing by $x\mathcal R_m(x)$ gives exactly the two sums.
The remaining terms give $\TT$ by subtraction. All identities extend
to $x=0$, and the derivative $\partial_1$ holds all spectators fixed.
\end{proof}

\subsection{Bounds on the operators}
Each operation can be estimated by allowing a small loss of radius.
For the bias estimate in Lemma~\ref{lem:top} we will also need one
bound with no loss of radius. Let $\|\cdot\|_\theta$ denote the supremum on the
closed polydisk of coordinate radius $\theta<1$. For $0<\theta<\rho<1$,
\begin{equation}\label{eq:opsbound}
 \|\TT f\|_\theta+\|\DD f\|_\theta+\|f'\|_\theta
       \le C_{\theta,\rho}\|f\|_\rho ,
 \qquad \|G_m\|_\theta+\|\mathcal R_m^{-1}\|_\theta\le C_\theta .
\end{equation}
We have $|\mathcal R_m|^2\ge(1-\theta)^2(m+4g)$ with $m+4g=g^{-1}+3g\ge2\sqrt3$.
Rationalize the difference in $G_m$ when $m\ge1$. For $\TT$ take
$|x|=\theta$ and apply the maximum principle, which even gives
$\|\TT f\|_\theta\le C_\theta\|f\|_\theta$.
The circle of radius $\rho$ and Cauchy's estimates handle $\DD$ and
differentiation. All bounds hold with spectator variables.
The data extend locally uniformly as $m\downarrow0$ to
\begin{equation}\label{eq:edgekernels}
 \mathcal R_0(x)=2\sqrt{1+x},\qquad G_0(x)=-x/\sqrt{1+x}.
\end{equation}

\section{Resolvent estimates under the wall constraint}
\label{sec:conditioning}
When the wall is close to the edge, we first work at distances large
compared with $2-a$. At these scales a substantial error in the
unconstrained particle counts is less likely than the wall event.
Closer to the wall we use the
repulsion between neighboring groups of particles to transfer control
of fluctuations inwards. The result, Proposition~\ref{prop:moments},
bounds the centered resolvent in every fixed $L^p$ norm.

Write $\delta_a=2-a$ and $t_i=c-\lambda_i$. Then
$\delta_a/2\le m\le\delta_a$, and under $\PP_a$ we have $t_i\ge m$.
Unless indicated otherwise, constants in this section depend only on $b$.

\begin{lemma}[Cost of the wall]\label{lem:wall-cost}
There are constants $C_b>0$, $M_0,N_0\ge1$ and $\delta_*>0$ such that
for $N\ge N_0$, $0<\delta_a\le\delta_*$ and $N\delta_a^{3/2}\ge M_0$,
\[
 P_N(a)\ge \tfrac14 e^{-C_b N^2\delta_a^3}.
\]
\end{lemma}
\begin{proof}
Shifting the entire diagonal of the tridiagonal matrix by order
$\delta_a$ would cost order $N^2\delta_a^2$ in the exponent. We shift
only the first $O(N\delta_a)$ entries, since the remaining block has
its right edge below the wall.
Dividing the tridiagonal matrix in \cite[\S2.3, Theorem 2.12]{DE} by
$\sqrt{bN}$ gives a matrix $\mathbf T_N$ with eigenvalue density
\eqref{eq:ensemble}, independent diagonal entries
$\mathcal N(0,1/(bN))$ and positive off-diagonal entries
$d_i=\chi_{2b(N-i)}/\sqrt{2bN}$, all mutually independent.
Its lower-right block after deleting $k=\lceil4N\delta_a\rceil$ rows and
columns has law $\sqrt{1-k/N}\,\mathbf T_{N-k}$.
Choose $\delta_*\le 1/32$, so $2k\le N/2$ for large $N$.
By tightness in \cite[Theorem 1.1]{RRV} choose $x_0=x_0(b)$ such that
\[
 \sup_{n\ge1}\PP\!\left(n^{2/3}(\lambda_{\max}(\mathbf T_n)-2)>x_0\right)
 \le 1/8.
\]
Take $M_0$ large enough that $2^{-1/6}M_0^{2/3}\ge x_0$.
For the full matrix and the block the standardized thresholds for a
displacement $\delta_a$ above their respective edges are
$\delta_a N^{2/3}$ and $\delta_a N^{2/3}(1-k/N)^{1/6}$. Both are at
least $x_0$. The largest eigenvalues of the full matrix and the block
are therefore bounded above by
$2+\delta_a$ and $2\sqrt{1-k/N}+\delta_a\le2-3\delta_a$,
respectively, each with failure probability at most $1/8$.
Also $\PP(\max_i d_i>2)\le Ne^{-c_b N}$ by the
chi-square exponential moment. All three events thus hold with probability
at least $1/2$.

Subtract $4\delta_a$ from the first $2k$ diagonal entries, obtaining $\widetilde{\mathbf T}$.
Set $\gamma_i=\cos\varphi_i$, $\eta_i=\sin\varphi_i$, with $\varphi_i$
equal to $0$ up to $k$, linear from $0$ to $\pi/2$ on $[k,2k]$,
and $\pi/2$ thereafter. Localizing a unit vector $u$ into $\gamma u,\eta u$
changes its quadratic form by at most
$2\sum_i d_i |u_i u_{i+1}|(1-\cos(\varphi_{i+1}-\varphi_i))
\le \pi^2/(2k^2)$. Each localized form is at most $2-3\delta_a$
times the squared norm of its vector, since $\gamma u$ is supported on
shifted sites and $\eta u$ is supported on the lower-right block,
where the shift can only decrease the form. Thus
$\lambda_{\max}(\widetilde{\mathbf T})\le 2-\delta_a$ since
$\pi^2/(2k^2)\le \pi^2\delta_a/(32N^2\delta_a^3)\le 2\delta_a$
for $N^2\delta_a^3\ge M_0^2$ with $M_0$ large.
Let $\mathfrak R$ be the likelihood ratio of the shifted matrix law
relative to the original one. Since $N\delta_a\ge1$ we have
$k\le5N\delta_a$, and the Gaussian shift gives
\[
 \E\mathfrak R^2=\exp[bN(2k)(4\delta_a)^2]\le\exp(C_bN^2\delta_a^3).
\]
Cauchy--Schwarz on the wall event now gives
$1/2\le\PP(\lambda_{\max}(\widetilde{\mathbf T})\le a)
\le(\E\mathfrak R^2)^{1/2}P_N(a)^{1/2}$.
\end{proof}

\begin{lemma}[Unconstrained particle counts]\label{lem:wall-counts}
There are constants $B_*,C,c_0>0$ and $0<\tau\le1/2$ such that
if $\delta_a\le T\le\tau$ and $NT^{3/2}\ge1$, then
\begin{equation}\label{eq:short-counts}
 \#\{i:0\le t_i<2T\}\le B_*NT^{3/2},\qquad
 \#\{i:T\le t_i<2T\}\ge B_*^{-1}NT^{3/2}
\end{equation}
outside an event of probability at most $Ce^{-c_0N^2T^3}$ under
\eqref{eq:ensemble}.
\end{lemma}
\begin{proof}
Take $E=c-3T/2$. Since $0\le2-c\le\delta_a\le T$, we have
$3T/2\le2-E\le5T/2$, in particular $E\in[-2,2]$.
The kernel $\mathcal P_T$ in Lemma~\ref{lem:filter}
is bounded below by $48/325$ for $|x-E|\le3T/2$, and
\[
 \int \mathcal P_T(x-E)\rho_{\rm sc}(x)\dd x
 \lesssim \int_{\R}\frac{\sqrt{T+|u|}}{1+(u/T)^4}\dd u
 \lesssim T^{3/2}.
\]
This gives the upper bound. For the lower bound use the function
$\mathcal P_{\varepsilon T}-85\varepsilon^4\mathcal P_T$ about the same $E$.
It is at most one everywhere and nonpositive for $|x-E|\ge T/2$,
since there $\mathcal P_{\varepsilon T}/\mathcal P_T\le (1+4)(1+16)\varepsilon^4$.
For $0<\varepsilon<1/2$ one has $\mathcal P_{\varepsilon T}\ge3/10$
and $\rho_{\rm sc}\gtrsim\sqrt T$ on $|x-E|\le\varepsilon T$.
The integral after subtraction is at least
$(c_1\varepsilon-c_2\varepsilon^4)T^{3/2}$. Fix $\varepsilon$
so that this is positive. The smaller kernel uses heights
$\varepsilon T,2\varepsilon T$ at the same $E\in[-2,2]$.
Applying \eqref{eq:filter} to each kernel
at deviations proportional to $NT^{3/2}$ proves \eqref{eq:short-counts}.
Enlarging the prefactor covers deviations less than one.
\end{proof}

On the ordered chamber $\lambda_N<\cdots<\lambda_1<a$, the Hessian
$H$ of the negative log density satisfies
\[
 u^THu=bN\sum_i u_i^2+2b\sum_{i<j}
               (u_i-u_j)^2/(t_i-t_j)^2.
\]
The confinement term alone gives $v^TH^{-1}v\le (bm^4)^{-1}$
when $|v_i|\le t_i^{-2}$. The interaction term improves this
bound on configurations with the counts above.

\begin{lemma}[Deterministic inverse Hessian bound]\label{lem:inverse-hessian}
Fix a configuration in the ordered chamber. Suppose
\eqref{eq:short-counts} holds at $s_j=2^jT$ for $0\le j\le J$, where
$m\le T$ and $\tau/2\le s_J\le\tau$. Then every real vector $v$
with $|v_i|\le t_i^{-2}$ satisfies
\begin{equation}\label{eq:short-hessian}
                   v^TH^{-1}v\lesssim T^2m^{-4}.
\end{equation}
\end{lemma}
\begin{proof}
For a test vector $u$, write $\mathcal E=u^THu$. Let
$I_-=\{i:m\le t_i<T\}$ and $I_j=\{i:s_j\le t_i<2s_j\}$,
leaving $t_i\ge2s_J$ for last. Write $n_I=|I|$ and
$U_I=(\sum_{i\in I}u_i^2/n_I)^{1/2}$ for each nonempty block.
The counts give $n_-\lesssim NT^{3/2}$ and $n_j\asymp Ns_j^{3/2}$.
For neighboring outer blocks the reverse triangle inequality on their
uniform product measure gives
\[
 |U_j-U_{j+1}|^2
 \le \frac{\sum_{i\in I_j,\,k\in I_{j+1}}(u_i-u_k)^2}{n_jn_{j+1}}
 \lesssim \frac{s_j^2\mathcal E}{n_jn_{j+1}}
 \lesssim \frac{\mathcal E}{N^2s_j}.
\]
The middle inequality uses $|t_i-t_k|\le3s_j$. The confinement term gives
$U_J\le(\mathcal E/(bNn_J))^{1/2}\lesssim_\tau\sqrt{\mathcal E}/N$.
Summing the geometric series $\sum_{l=j}^J s_l^{-1/2}$ now yields
$U_j\lesssim\sqrt{\mathcal E}/(N\sqrt{s_j})$.
Hence $\sum_{i\in I_j}|v_i u_i|\le n_j s_j^{-2}U_j
\lesssim\sqrt{\mathcal E}/s_j$.
If the inner block is nonempty, the same product inequality gives
$U_-\le U_0+CT\sqrt{\mathcal E/(n_-n_0)}$. No lower count estimate
on $I_-$ is needed, since
\[
 n_-U_-\lesssim
 \left(\frac{n_-}{N\sqrt T}+T\sqrt{\frac{n_-}{n_0}}\right)
 \sqrt{\mathcal E}\lesssim T\sqrt{\mathcal E}.
\]
Thus $\sum_{i\in I_-}|v_i u_i|\le m^{-2}n_-U_-\lesssim Tm^{-2}\sqrt{\mathcal E}$.
Finally the far particles contribute at most
$\tau^{-2}\sqrt{\mathcal E/b}$ by confinement.
Since $\sum s_j^{-1}\le2/T$ and $m\le T\le\tau$,
$|v\cdot u|\lesssim Tm^{-2}\sqrt{\mathcal E}$, which proves
\eqref{eq:short-hessian} by duality.
\end{proof}

\begin{lemma}[Averaged bounds]\label{lem:averaged-wall}
For $N\ge N_0$, $a<2$, $Nm^{3/2}\ge M_0$ and any random real vector
$v$ with $|v_i|\le t_i^{-2}$, put
\[
 \mathfrak V=v^TH^{-1}v,\qquad \Sigma_2=N^{-1}\sum_i t_i^{-2}.
\]
For every fixed $p\ge1$ one has
\[
 \E_a\big[(m^2\mathfrak V)^p+(m^{1/2}\Sigma_2)^p\big]\lesssim_p1.
\]
\end{lemma}
\begin{proof}
First suppose $0<\delta_a\le\delta_*$. The bound on the failure
probability at the smallest scale may stay fixed as $N$ grows.
We apply Lemma~\ref{lem:inverse-hessian} starting at the first
scale from which all counts succeed. Choose $K\ge2$ so large that
$8C_b/K^3\le c_0/2$, using $C_b$ from Lemma~\ref{lem:wall-cost}
and $c_0$ from Lemma~\ref{lem:wall-counts}. Decrease $\delta_*$
so that $K\delta_*\le\tau/2$. Set $T_i=2^iKm$ and stop at
the first $I$ with $T_I\ge\tau/2$. Let $G_i$ be the event
\eqref{eq:short-counts} at $T_i$ and put
$A_i=\bigcap_{l=i}^I G_l$, $A_{-1}=\varnothing$.
Since $N\delta_a^{3/2}\ge Nm^{3/2}\ge M_0$ and $\delta_a\le2T_i/K\le T_i$,
both probability estimates apply. They give
\[
 \PP_a(G_i^c)\le \frac{\PP(G_i^c)}{P_N(a)}
 \le 4C\exp\{C_bN^2\delta_a^3-c_0N^2T_i^3\}
 \le 4C e^{-c_0N^2T_i^3/2}.
\]
The disjoint events $A_i\setminus A_{i-1}$, together with $G_I^c$,
partition the space. We bound $\PP_a(A_0)$ by one. For $i\ge1$,
$A_i\setminus A_{i-1}=A_i\cap G_{i-1}^c$, so the preceding bound
at scale $i-1$ suffices without independence between scales.
On $A_i$, \eqref{eq:short-hessian} and the upper counts give
\[
 m^2\mathfrak V\lesssim (T_i/m)^2,\qquad
 \Sigma_2\lesssim T_i^{3/2}m^{-2}+\sum_{l=i}^I T_l^{-1/2}+1
       \lesssim m^{-1/2}(T_i/m)^{3/2}.
\]
The three terms for $\Sigma_2$ come from $[m,T_i)$, the outer blocks
and $[2T_I,\infty)$. On $G_I^c$ use $\mathfrak V\le(bm^4)^{-1}$
and $\Sigma_2\le m^{-2}$. For any fixed $p\ge1$ this yields
\[
 \E_a\big[(m^2\mathfrak V)^p+(m^{1/2}\Sigma_2)^p\big]
 \lesssim_p 1+\sum_{i=1}^I 2^{2pi} e^{-c_0N^2T_{i-1}^3/2}
                  +m^{-2p}e^{-c_0N^2\tau^3/16}\lesssim_p1 .
\]
The sum is bounded uniformly because $N^2T_{i-1}^3\ge
2^{3(i-1)}K^3M_0^2$, and $m^{-1}\le(N/M_0)^{2/3}$.

For $\delta_a\ge\delta_*$ one has $m\ge\delta_*/2$. The direct
bounds $\Sigma_2\le m^{-2}$ and $\mathfrak V\le(bm^4)^{-1}$ then
suffice, with constants depending on the fixed $\delta_*$.
\end{proof}

\begin{proposition}[Conditional resolvent bounds]\label{prop:moments}
For $N\ge N_0$,
$a<2$, $Nm^{3/2}\ge M_0$, every fixed $0<\theta<1$ and every fixed $p\ge1$,
\[
 \mathbb E_a N^{-1}\sum_i t_i^{-2}\lesssim m^{-1/2},
 \qquad
 \sup_{|z-c|\le\theta m}\|Z(z)-\mathbb E_a Z(z)\|_{L^p(\mathbb P_a)}
 \lesssim_{p,\theta} m^{-1}.
\]
Consequently $|w'|\lesssim_\theta m^{-1/2}$ on the same disk.
\end{proposition}
\begin{proof}
The first estimate follows from Lemma~\ref{lem:averaged-wall}.
To bound fluctuations we use the Brascamp--Lieb inequality
\cite[Theorem~4.1, (4.5)]{BL} for a real test function $f$,
\[
 \Var_a(f)\le \E_a[\nabla f^T H^{-1}\nabla f].
\]
We apply it under $\PP_a$ on the ordered chamber. By symmetry, ordering
leaves the law of the resolvent and its powers unchanged.
The count events served only to
bound the moments of $\mathfrak V$ and $\Sigma_2$.

To justify the domain, apply its whole-space form with
$-2b\log s$ on each gap $s=\lambda_i-\lambda_j$, $i<j$, continued below $s=\epsilon$
by its quadratic Taylor polynomial there, and add the convex potential
$\epsilon^{-1}(\lambda_1-a)_+^4$. These $C^2$ potentials have Hessian
$\ge bN I$. As $\epsilon\downarrow0$ their densities converge almost
everywhere to the chamber density times its wall indicator and each
unnormalized density is dominated by a fixed Gaussian times a polynomial. On $s<\epsilon\le1$ the extended pair potential is nonnegative.
On the open chamber under the wall the Hessian converges to $H$.
The inverse Hessians are bounded by $(bN)^{-1}I$ on the whole space.
Dominated convergence, also for the normalizing integrals, proves
the assertion for restrictions of bounded smooth functions with
bounded gradient. At fixed spectral parameters in the disk, the
resolvents and their fixed powers on the chamber admit such extensions, by
extending each coordinate resolvent smoothly across $a$ and cutting it off before any real pole.

Fix $|z-c|\le\theta m$ and allow constants to depend on $\theta$.
For a centered real or imaginary part $Y_{\rm c}$ of $Z(z)$ one has
$|\partial_iY_{\rm c}|\le(1-\theta)^{-2}t_i^{-2}$.
Put $\mathfrak V=\nabla Y_{\rm c}^T H^{-1}\nabla Y_{\rm c}$.
Lemma~\ref{lem:averaged-wall} gives $\|\mathfrak V\|_p\lesssim_p m^{-2}$
by rescaling the gradient by $(1-\theta)^2$. Brascamp--Lieb first gives $\|Y_{\rm c}\|_2\lesssim m^{-1}$.
Applying it to $Y_{\rm c}^p$ for an integer $p\ge2$ and using
H\"older's inequality yields
\[
 \|Y_{\rm c}\|_{2p}^{2p}
 \le \|Y_{\rm c}\|_{p}^{2p}
      +p^2\|Y_{\rm c}\|_{2p}^{2p-2}\|\mathfrak V\|_p .
\]
If the first term is at least half the left side, the previous
moment controls the new one. Otherwise divide by
$\|Y_{\rm c}\|_{2p}^{2p-2}$ and use $\|\mathfrak V\|_p\lesssim_p m^{-2}$.
Iteration at dyadic powers and monotonicity of norms prove the claim.
Finally $|z-\lambda_i|\ge(1-\theta)t_i$ gives the derivative bound.
\end{proof}

\section{The uniform expansion at a moving wall}\label{sec:iterate}
The preceding bounds apply to fluctuations about $w$. Replacing $w$
by the explicit $w_0$ requires a choice between the two branches of a
quadratic inequality. The normalization of probability transforms far
to the left selects the small branch for the entire interval of walls.
\begin{lemma}[Bias and moment bounds]\label{lem:top}
There is a common threshold $M_0$ such that for $N\ge N_0$, $h\le M_0^{-1}$,
each fixed $k\ge1$ and $0<\theta\le3/4$ one has
$\|\mm_k\|_\theta\le C_{k,b}$.
\end{lemma}
\begin{proof}
At radius $\theta=3/4$ put
\[
 \Delta(x)=\frac{w(c+mx)-w_0(c+mx)}{\sqrt m}=h\mm_1(x).
\]
Differentiating in $x$ gives
$G_m'(x)+h\mm_1'(x)=\sqrt m\,w'(c+mx)$.
Multiply \eqref{eq:raw} for $k=1$ by $h$ to obtain
\[
 \Delta(x)=\TT\!\left[h^2\mm_2(\cdot,\cdot)_{\rm diag}
                 +h\xi\sqrt m\,w'(c+m\,\cdot)\right](x).
\]
Since $h^2\mm_2(x,x)=\Delta(x)^2+h^2\E_a[(Y(x)-\E_aY(x))^2]$,
Proposition~\ref{prop:moments} and the same-radius bound for $\TT$ give
\[
 \Delta_*:=\|\Delta\|_{3/4}\le C\Delta_*^2+C(h+h^2).
\]
For each fixed $N$, $\Delta_*$ is continuous in $a$ by translation to the
fixed domain, Gaussian domination on compact wall intervals and
compactness of the disk. As $a\to-\infty$, $\Delta_*\to0$ since the two
probability transforms are bounded by $4/m$. Choose $\epsilon>0$
with $C\epsilon<1/4$ and then $M_0$ so large that $C(h+h^2)<\epsilon/2$.
The allowed walls form an interval from $-\infty$ since $m$ decreases.
The inequality excludes $\Delta_*=\epsilon$ throughout that interval,
so $\Delta_*<\epsilon$ and $\Delta_*\le C'h$. This bounds $\mm_1$.
Proposition~\ref{prop:moments} now bounds
$\|Y(x)\|_{L^k(\PP_a)}$ uniformly. H\"older's inequality bounds the
products, including all coincidences.
\end{proof}

\subsection{An induction on the order and the number of arguments}
For a family $f=(f_k)_{k\ge0}$, let $(\mathcal A f)_k$ denote the
first line of \eqref{eq:raw} with $f$ in place of $\mm$, and
$(\mathcal B f)_k$ the remaining two lines with $h$ removed.
These operators depend on $m,b$, and act for $k\ge1$. Set
$M_{k,-1}=0$, $M_{0,j}=\mathbf 1_{\{j=0\}}$ for $j\ge0$. Define
\begin{equation}\label{eq:recurrence}
 M_{k,j}=(\mathcal A M_{\cdot,j})_k+
         (\mathcal B M_{\cdot,j-1})_k,\qquad k\ge1,\quad j\ge0 .
\end{equation}
Every term on the right has strictly smaller $k+2j$ than the left.
The only term that increases $k$ by one uses order $j-1$.
This defines a single family
of holomorphic functions on the unit polydisks. They are bounded on
every fixed smaller polydisk uniformly in $m>0$ and converge there
as $m\downarrow0$ to the same recursion with \eqref{eq:edgekernels}.
Both assertions follow by finite induction using \eqref{eq:opsbound}
on slightly larger disks at each step.

\begin{proposition}[Uniform expansion]\label{prop:iterate}
For all fixed $k,J\ge0$, $0<\theta<3/4$, $N\ge N_0$ and
$Nm^{3/2}\ge M_0$, one has, uniformly over the wall,
\begin{equation}\label{eq:mexp}
 \left\|\mm_k-\sum_{j=0}^J h^j M_{k,j}\right\|_\theta
       \le C_{k,J,\theta,b}\, h^{J+1}.
\end{equation}
The estimate holds for every fixed mixed spectral derivative in
the scaled variables, with a constant also depending on that derivative.
\end{proposition}
\begin{proof}
Write $E_{k,J}$ for the difference and $E_{k,-1}=\mm_k$.
By linearity there is the exact remainder equation
\[
 E_{k,J}=(\mathcal A E_{\cdot,J})_k+
           h(\mathcal B E_{\cdot,J-1})_k,\qquad k\ge1 .
\]
For $J\ge0$, $E_{0,J}=0$. The boundary values at $J=-1$ are bounded
by Lemma~\ref{lem:top}. Divide by $h^{J+1}$ and induct on $k+2J$,
stopping at either boundary. At every step use \eqref{eq:opsbound}
on two radii $\theta<\rho<3/4$. The diagonal restriction of a
holomorphic function has norm at most its polydisk norm.
A path takes at most $k+2J+1$ steps, visiting moments of order
at most $k+J+1$. Finitely many nested radii therefore suffice,
independently of the wall and $N$. A further use of Cauchy's formula
bounds the derivatives.
\end{proof}

At fixed $m>0$ and $N\to\infty$, uniqueness of power asymptotics in
$h$ proves symmetry of all $M_{k,j}$, inherited also at $m=0$.
The coefficients needed in \eqref{eq:logder} are
\begin{equation}\label{eq:trace-coeff}
 V_j(m)=M_{2,j}(0,0)+\xi\,\partial_1 M_{1,j}(0).
\end{equation}
They are uniformly bounded and have limits $V_j(0)$ at the edge.
For $j=0$ the recursion gives $M_{1,0}=\xi \mathcal J_m$ and
$M_{2,0}(x,y)=\xi^2 \mathcal J_m(x)\mathcal J_m(y)+B K_m(x,y)$.
Consequently
\begin{equation}\label{eq:Vzero}
 V_0(m)=\xi^2\{\mathcal J_m(0)^2+\mathcal J_m'(0)\}+B K_m(0,0).
\end{equation}

\section{The left-tail constant and the edge limit}\label{sec:normalization}

The leading three terms of the logarithmic derivative in
\eqref{eq:logder} must be integrated before taking the edge limit.
Terms of higher order have integrable bounds after rescaling. This
distinction is what makes it possible to compute the constant at one
endpoint and the inverse powers at the other.

\subsection{Primitives and the far-left boundary} Put $p=b+b^{-1}-2$, $\eta=\sqrt{m/(m+4g)}$,
and define
\begin{align*}
 F&=3-\frac{1}{2g^2}-\frac52g^2+\frac34g^4+\log g,\\
 G&=\log\frac{g(1+\eta)}{1-\eta}-\frac12-
                \frac{\eta(3g^2-1)}{1+\eta},\\
 U&=\frac16\log\frac{1+3\eta^2}{4}-\frac14\log\eta,
 \qquad V=\log\frac{1+\eta}{2}-U.
\end{align*}
These are the Gaussian coefficient functions of
\cite[eqs.~(4-13)--(4-16)]{BEMN}, up to additive constants. In those formulas take
$t=1$, $\gamma=g$, $\alpha=-m$ and $s=(1+\eta)/(1-\eta)$.
Write $\mathfrak d_N=N+bN(N-1)$, $\mathcal S_N=\sum_{j=1}^N\log\Gamma(1+jb)$ and set
\begin{align}
 \mathcal L_N&=\mathcal S_N-\log\Gamma(1+bN)-\frac{\mathfrak d_N}{2}\log(bN)
                                      -\frac N2\log(2\pi),\notag\\
 \Phi_N(a)&=bN^2F+(b-1)NG+U+pV+\mathcal L_N.\label{eq:normalized-Q}
\end{align}

\begin{lemma}\label{lem:matching}
With $V_0$ as in \eqref{eq:Vzero},
\begin{equation}\label{eq:Q-derivative}
 \Phi_N'=-bN^2\mu_0+(b-1)Nm w_0'(c)+b V_0(m)/m .
\end{equation}
At fixed $N$, $\log P_N(a)-\Phi_N(a)\to0$ as $a\to-\infty$.
At fixed $r>0$,
\begin{equation}
 \lim_{N\to\infty}\Phi_N(2-rN^{-2/3})
 =-\frac{\beta r^3}{24}+\alpha_\beta r^{3/2}
       +\kappa_\beta\log r+\chi_\beta.\label{eq:Q-edge}
\end{equation}
\end{lemma}

\begin{proof}
For the derivative, use $g^2=(1-\eta^2)/(1+3\eta^2)$ and
$4m\,d\eta/da=-\eta(1-\eta^2)(1+3\eta^2)$. In the scaled coordinates of Section~\ref{sec:ward},
\[
 \frac{G_m(u)}{\mathcal R_m(0)}
 =\frac u2\left(\eta-\sqrt{\frac{1+\eta^2u}{1+u}}\right),\qquad
 \frac{\mathcal R_m(u)}{\mathcal R_m(0)}
 =\sqrt{(1+u)(1+\eta^2u)}.
\]
Using the repeated node at zero in \eqref{eq:ops}, we obtain
\[
 K_m(0,0)=[u^3]\frac{(1+u)G_m(u)}{\mathcal R_m(0)}
 =-\tfrac12[u^2]\sqrt{(1+u)(1+\eta^2u)}=\frac{(1-\eta^2)^2}{16}.
\]
Expanding $\mathcal J_m=\TT G_m'$ through degree one gives
\begin{align*}
 \mathcal J_m(0)&=\eta(1-\eta)/2,\\
 16\mathcal J'_m(0)&=-(1-\eta^2)(1+3\eta^2)-4\eta(1-\eta)(1+\eta^2).
\end{align*}
Differentiation with respect to $a$ gives
\[
 F'=gm^2,\qquad G'=m(1-\eta^{-1})/2=m w_0'(c),\qquad
 mU'=K_m(0,0),\qquad mV'=\mathcal J_m(0)^2+\mathcal J'_m(0).
\]
Since $p=b\xi^2$ and $bB=1$, these identities prove
\eqref{eq:Q-derivative}.

For the first endpoint, write $a=-A$ and substitute
$\lambda_i=-A-z_i/A$ in the constrained Gaussian integral. For each
fixed $N$, after factoring out $e^{-bN^2 A^2/2} A^{-\mathfrak d_N}$, the remaining
integrand converges on $\mathbb R_+^N$ to
$e^{-bN\sum z_i}|\Delta(z)|^{2b}$, which also dominates it.
The Laguerre and Gaussian integrals \cite[eqs.~(A.6), (C.2)]{BEMN}, in the same unordered
convention, give the ratio to the unrestricted Gaussian integral
\[
 \frac{(bN)^{-\mathfrak d_N}\prod_{j=1}^N
          \frac{\Gamma(1+jb)\Gamma(1+(j-1)b)}{\Gamma(1+b)}}
      {(2\pi)^{N/2}(bN)^{-\mathfrak d_N/2}
        \prod_{j=1}^N\frac{\Gamma(1+jb)}{\Gamma(1+b)}}
   =e^{\mathcal L_N}.
\]
Thus $\log P_N(-A)+bN^2 A^2/2+\mathfrak d_N\log A\to \mathcal L_N$.
On the other hand, $Ag\to1$, and the definitions give
$F+a^2/2-\log g\to0$, $G+\log g\to0$, $U,V\to0$. Since
$bN^2-(b-1)N=\mathfrak d_N$, equation \eqref{eq:normalized-Q} has the same limit
after the same subtraction.

It remains to compute the order-one part of $\mathcal L_N$. With
$H(t)=t/(e^t-1)-1+t/2-t^2/12$, put
$I_\beta=\int_0^\infty H(t)/[t^2(e^{bt}-1)]\,dt$.
Summing Binet's formula for $\log\Gamma(1+jb)$ gives
\begin{align*}
 \mathcal S_N={}&b\sum_{j=1}^N j\log j+\tfrac12\log(N!)
 +(b\log b-b)\tfrac{N(N+1)}2+\tfrac N2\log(2\pi b)\\
 &+\frac{1}{12b}\sum_{j=1}^N\frac1j+I_\beta+O_b(N^{-2}).
\end{align*}
Indeed the term omitted from the finite geometric sum is the integral
defining $I_\beta$ with an extra factor $-e^{-bNt}$. Its undamped
integrand is $O_b(t)$ at zero and $O_b(e^{-bt})$ at infinity.
The only non-elementary summation constant here follows from
$\sum j\log j=\zeta'(-1,N+1)-\zeta'(-1)$ and Euler--Maclaurin summation,
\[
 \sum_{j=1}^N j\log j=
 (N^2/2+N/2+1/12)\log N-N^2/4+1/12-\zeta'(-1)+O(N^{-2}).
\]
Inserting this, Stirling's formula and the harmonic sum into $\mathcal L_N$
gives
\[
 \mathcal L_N=-\tfrac34 bN^2+\tfrac{b-1}{2}N
     +\tfrac{p-1}{12}\log N
     +b(1/12-\zeta'(-1))+\frac{\gamma_{\rm E}}{12b}
     -\tfrac14\log(2\pi)-\tfrac12\log b+I_\beta+O_b(N^{-1}).
\]

Finally $\delta_a=2-a=8\eta^2+O(\eta^4)$ as $a\uparrow2$.
Taylor expansion in $\eta$ gives
\begin{align*}
 F&=3/4-\delta_a^3/12+O(\delta_a^4),&
 G&=-1/2+(\sqrt2/3)\delta_a^{3/2}+O(\delta_a^2),\\
 U&=-\tfrac18\log\delta_a+\tfrac1{24}\log2+O(\delta_a),&
 V&=\tfrac18\log\delta_a-\tfrac{25}{24}\log2+O(\sqrt{\delta_a}).
\end{align*}
At $\delta_a=rN^{-2/3}$ the three growing terms of $\mathcal L_N$ cancel. The
remaining $\log 2$ coefficient is $(1-25p)/24
=17/8-25(b+b^{-1})/24$, giving precisely \eqref{eq:Q-edge}.
\end{proof}

\subsection{Uniform integration and the soft-edge limit}\label{sec:transfer}
\begin{theorem}[Uniform finite-$N$ wall expansion]\label{prop:integral}
For each fixed $J\ge0$, uniformly for $N\ge N_0$ and $Nm(a)^{3/2}\ge M_0$,
\begin{align}
 \log P_N(a)={}&\Phi_N(a)+b\sum_{j=1}^J N^{-j}
       \int_{m(a)}^\infty \frac{\rho(u)V_j(u)}{u^{1+3j/2}}\,du
       +O_{b,J}\big((Nm(a)^{3/2})^{-J-1}\big),\label{eq:integral}\\
 &\rho(u)=-\frac{da}{du}=\frac{1+3g^2}{1+g^2},
                \qquad u=g^{-1}-g .\notag
\end{align}
\end{theorem}
\begin{proof}
By \eqref{eq:logder}, Proposition~\ref{prop:iterate} for $k=1,2$,
\eqref{eq:Vzero} and \eqref{eq:Q-derivative}, one has
\[
 (\log P_N-\Phi_N)'(a)=\frac{b}{m}
    \left(\sum_{j=1}^J h^j V_j(m)+O_{b,J}(h^{J+1})\right).
\]
Here $b\xi^2=p$. The endpoint discrepancy vanishes at fixed $N$ by
Lemma~\ref{lem:matching}. All walls traversed from $-\infty$ are
admissible, and $1\le\rho(u)\le2$. Integration of the error is bounded
by a constant times
\[
 N^{-J-1}\int_{m(a)}^\infty u^{-1-3(J+1)/2}\,du
   =\frac{2}{3(J+1)}h^{J+1}.
\]
This proves \eqref{eq:integral}.
\end{proof}

\begin{proof}[Proof of Theorem~\ref{thm:tails} for the left tail]
Fix any $r>2M_0^{2/3}$ and put $a_N=2-rN^{-2/3}$, $m_N=m(a_N)$.
Then $Nm_N^{3/2}\ge(r/2)^{3/2}$ for every $N$ and
$N^{2/3}m_N\to r/2$. For $j\ge1$ change variables $u=m_N v$ in
the $j$th term of \eqref{eq:integral}. It becomes
\[
 \frac{b}{(Nm_N^{3/2})^j}\int_1^\infty
        \rho(m_N v) V_j(m_N v)\,\frac{dv}{v^{1+3j/2}}.
\]
The bounded factors converge pointwise to $2V_j(0)$. Dominated
convergence gives the limit $d_j^-(\beta)r^{-3j/2}$ with
\begin{equation}\label{eq:dj}
             d_j^-(\beta)=\frac{4b\,2^{3j/2}}{3j}V_j(0).
\end{equation}
The bound on the remaining error is uniform in $N$ and is at most
$C_{b,J} r^{-3(J+1)/2}$. Exponentiate the two inequalities, use
\eqref{eq:Q-edge} and take $N\to\infty$ at every continuity point
$-r$ of the limiting law. The lower bound is strictly positive.
Approximation by continuity points $-r_i\downarrow-r$ and right continuity
extend both inequalities to every $r$ above the threshold. Taking
logarithms proves \eqref{eq:main}. Its coefficients are independent of
truncation by \eqref{eq:recurrence}, and unique by taking the first
index of disagreement in two purported expansions. We compute the first
coefficients in Section~\ref{sec:coeff}.
\end{proof}

\section{The left-tail polynomials}\label{sec:coeff}

\subsection{Finite computation and weight}
Only Taylor coefficients at the origin enter \eqref{eq:trace-coeff}.
We now give the finite rules for obtaining them at $m=0$. Treat $\xi,B$ temporarily as
independent indeterminates of weights $1,2$ respectively. Write
$U=\sqrt{1+x}$ and $W=\sqrt{1+y}$. Directly from \eqref{eq:ops},
\begin{equation}\label{eq:bases}
 \mathcal J_0(x)=-\frac{U-1}{4U^2(U+1)},\qquad
 K_0(x,y)=\frac1{4UW(U+W)^2}.
\end{equation}
For the second identity, $(1+x)G_0(x)=-x\sqrt{1+x}$, so removing the
node zero leaves the negative of the second divided difference of
$\sqrt{1+x}$ at $x,y,y$. The first divided difference is $1/(U+W)$.

For $f(t)=\sum f_i t^i$ the coefficients of $x^i$ in $\mathcal R_0\mathcal T_0 f$
and of $x^i y^l$ in $\mathcal R_0\mathcal D_0 f$ are, respectively,
\begin{equation}\label{eq:jets}
 f_{i+1}+f_i,\qquad (l+1)(f_{i+l+3}+f_{i+l+2}).
\end{equation}
Expand the contour factors geometrically to get the second rule.
Convolve with $[x^a]\mathcal R_0^{-1}=(-1)^a\binom{2a}{a}/(2\cdot4^a)$.
A diagonal coefficient of order $s$ is the sum over $i+l=s$.
Each recursion step increases the required total Taylor degree by at
most three, and decreases $k+2j$. Thus to compute $V_j(0)$ it suffices,
for example, to use jets of total degree at most $1+3(2+2j)$ at the
bottom, keeping the orders requested by the preceding steps.
For clarity, applying these rules to \eqref{eq:trace-coeff} gives
\[
\begin{array}{c|l}
 j & V_j(0)\\ \hline
 0 &(B-\xi^2)/16\\
 1 &-27\xi^3/256+31B\xi/512\\
 2 &-595\xi^4/4096+487B\xi^2/8192+9B^2/1024 .
\end{array}
\]
Substitution in \eqref{eq:dj} gives $d_1^-$ in \eqref{eq:first} and
\[
 d_2^-=\frac{3}{64b}+\frac{487}{1536}\xi^2-\frac{595}{768}b\xi^4.
\]

The five summands in \eqref{eq:recurrence} have input indices
$(k-1,j),(k-2,j),(k+1,j-1),(k,j-1),(k-1,j-1)$ with multipliers
$\xi,B,1,\xi,B$ respectively, apart from operators independent of $\xi,B$.
Induction gives weight $k+j$ for $M_{k,j}$, hence weight $j+2$ for
$V_j(0)$. At any fixed weight $w$ the polynomials
$X^g(1-X)^{w-2g}$ are linearly independent by their distinct orders
at zero. Thus symmetry in the spectral arguments, proved for $B=1/b$, $\xi=1-B$, for all
$b>0$, holds coefficientwise for independent $B,\xi$. For $j\ge1$ define
\begin{equation}\label{eq:left-poly}
 V_j(0)=\sum_{2g+l=j+2} v_{g,l} B^g \xi^l,\qquad
 L_j(X)=2^{5j+4}\!\sum_{2g+l=j+2} v_{g,l} X^g(1-X)^l .
\end{equation}
Here $g,l$ are nonnegative integers. Each summand satisfies
\eqref{eq:reciprocal} since $2g+l=j+2$. In particular, the exponent
in \cite[(1-21)]{BN} (arXiv v1) must be $j+2$, as is already visible from $L_1$.
The first four evaluations of \eqref{eq:left-poly} are
\begin{align*}
 L_1(X)&=-54+193X-193X^2+54X^3,\\
 L_2(X)&=-2380+10494X-16084X^2+10494X^3-2380X^4,\\
 L_3(X)&=-119862+608591X-1199970X^2+1199970X^3\\
       &\qquad -608591X^4+119862X^5,\\
 L_4(X)&=-6934548+38372130X-88065060X^2+113448492X^3\\
       &\qquad -88065060X^4+38372130X^5-6934548X^6.
\end{align*}

\subsection{Relation to the formal hard-wall calculation}
We use the solved loop equations of \cite{BEMN} (arXiv v4) and
recover the stable free energies by integrating the wall derivative.

\begin{proposition}\label{prop:left-ident}
For $j=2g+l-2\ge1$, the stable coefficients in \cite[(5-26)]{BEMN}
determined by these equations are
\begin{equation}\label{eq:stable-coefficient}
 \widehat F^{g,l}=\frac{4v_{g,l}}{3j}.
\end{equation}
The polynomials in \eqref{eq:left-poly} coincide with those of
\cite[\S1.4, display preceding (1-21)]{BN}.
\end{proposition}
\begin{proof}
We compare the two recursions before taking the singular limit.

\paragraph{The hard-wall equations.}
In \cite[(2-11), (2-17)--(2-18), (2-20), (2-24)--(2-26), (2-30)--(2-31)]{BEMN} set the
potential to $x^2/2$, their $t$ to one and their $\beta$ to $b$.
The one-point polynomial term is then $N$ and all higher polynomial
terms vanish, since the potential's divided derivative is constant.
After multiplying by $z-a$, the wall derivative in each equation is
independent of the distinguished variable $z$.

We pass between ordinary moments and cumulants as follows.
Insert $\exp(\sum_i t_i Z(v_i))$ as test function in \eqref{eq:ibp}
and divide by its expectation, using formal variables $t_i$.
Logarithmic derivatives of the normalizing series give the connected
resolvents. Under this tilt the mean of the squared resolvent is the
square of the tilted mean plus its connected second moment. The
coefficient of a product of distinct $t_i$ in the square therefore
gives the subset sum, with the two leading linear terms moved to
the left in (2-31). To check the insertion sign in that equation,
put $f(z)=1/(z-\lambda)$. Then
\[
 (z-a)\partial_v\frac{f(z)-(v-a)f(v)/(z-a)}{z-v}
       =-\frac{a-\lambda}{(z-\lambda)(v-\lambda)^2}.
\]
This is the negative of the insertion on the right of \eqref{eq:ibp},
as required when solving with $z-2w_0$ on the left. Subtraction at $c$
gives the positive divided-difference term of \eqref{eq:raw}.
In particular, the sign here agrees with the solved equations
\cite[(2-31) and (3-40)--(3-43)]{BEMN}.
The plus sign before the insertion on the right of the unsolved
equation (2-19) of that version is inconsistent with (2-31).
Indeed, dropping the factor $(v-a)/(z-a)$ changes the differentiated
expression by a multiple of $f'(v)$ independent of $z$, which disappears
on subtraction.
The integration by parts above fixes the sign directly.
Conversely, multiplying back by the normalizing series restores the
ordinary moments by the partition formula. Centering and rescaling
amount to multiplying that series by the deterministic exponential
and rescaling its variables. These operations commute with projection
since all other arguments are held fixed. All operations can be made at
each finite degree in the insertions.

\paragraph{The connected equations.}
Let $\mathcal C_k(x,I)$ denote the formal series of the joint
cumulant of the $k$ variables $Y$, obtained from the ordinary moments
by the partition formula. It has no negative powers of $h$. Equivalently,
apply \eqref{eq:scaled} with the source $\exp(\sum_i t_iY(y_i))$,
subtract at zero, divide by the source expectation and differentiate
once in each $t_i$ at zero. This gives
\begin{align*}
 \mathcal C_k(x,I)={}&\mathbf1_{\{k=1\}}\xi\mathcal J_m(x)
   +\mathbf1_{\{k=2\}}B K_m(x,y_1)\\
 &+h\TT\left[\mathcal C_{k+1}(u,u,I)
      +\xi\partial_u\mathcal C_k(u,I)
      +\sum_{J\subseteq I}\mathcal C_{1+|J|}(u,J)
                 \mathcal C_{k-|J|}(u,I\setminus J)\right](x)\\
 &+hB\sum_i\big(\DD[\mathcal C_{k-1}(\cdot,I_i)]\big)(x,y_i).
\end{align*}
The first line includes only the term appropriate to $k$, if any.
The bracket uses $u$ as the variable of $\TT$. The subset sum
includes both endpoints, counted once when $I$ is empty.
The two terms from the differentiated field are obtained just as
in Proposition~\ref{prop:rec}, since the source derivative acting
on the field insertion leaves a tilted one-point mean.

\paragraph{The powers of $N$, $b$ and $\xi$.}
To verify \cite[(2-24)--(2-26)]{BEMN}, observe that at fixed $m$
the same weight calculation as at $m=0$ applies,
since the operators are still independent of $B,\xi$. By the
partition formula the coefficient of $h^d$ has weight $k+d$.
It is divisible by $B^{k-1}$ by induction on $d$. Indeed this holds
at $d=0$, and in a product the two minimum exponents add to
$|J|+(k-|J|-1)=k-1$. The last term supplies the missing factor
$B$, and the other terms already have enough. Thus every monomial
has the form
\[
 B^{g+k-1}\xi^l h^d,\qquad d=2g+l+k-2,\qquad g,l\ge0.
\]
Undoing the scaling, the corresponding power for the connected
resolvent is $N^{2-2g-l-k}b^{1-g-k}\xi^l$. For $k=1$ one also
restores $Nw_0$. This proves the required grading for the actual
coefficients, including the cancellations in the connected moments
of order $k>2$.

\paragraph{The free energy and its singularity.}
Since $c$ is the zero of $z-2w_0(z)$ outside the cut,
regularity there is precisely the pole cancellation on the physical
sheet required in \cite[after (3-43)]{BEMN}.
Uniqueness in \eqref{eq:recurrence} identifies the resulting formal
series term by term. For the wall derivative the remaining scalar
equation is (2-17) evaluated at $c$, equivalently \eqref{eq:logder}.
The formal free-energy coefficient multiplying $N^{-j}$ has derivative
$b m^{-1-3j/2}V_j(m)$ for $j\ge1$. Its leading singularity on integration
is $4b V_j(0)m^{-3j/2}/(3j)$ in the sense of a scaled limit, since
$\rho(0)=2$. Any additive constant drops out of this limit.
Now $m=(2-a)/2+O((2-a)^2)$, so $N^{2/3}m\to\eta=r/2$
in the notation of \cite[(5-41)]{BEMN}. The coefficient of
$\eta^{-3j/2}$ in their (5-26) is therefore $4bV_j(0)/(3j)$.
The multipliers $b^{1-g}\xi^l$ at fixed $j$ are linearly independent
by their distinct leading powers as $b\to\infty$. Comparing with
\eqref{eq:left-poly} proves \eqref{eq:stable-coefficient}.

Write $L_j^{\rm BN}$ for the polynomial in
\cite[\S1.4, display preceding (1-21)]{BN}. Changing from $\eta$ to
$r=2\eta$ gives two expressions for the coefficient of
$r^{-3j/2}$ in the same formal logarithm. Equating them gives
\[
 \frac{b\,L_j^{\rm BN}(1/b)}{3j\,2^{7j/2+2}}
     =\frac{4b\,2^{3j/2}}{3j}V_j(0)
     =\frac{b\,L_j(1/b)}{3j\,2^{7j/2+2}} .
\]
As $b>0$ varies this is a polynomial identity, proving the claim.
\end{proof}

\begin{proof}[Proof of Theorem~\ref{thm:polynomial} for the left tail]
The analytic expansion in Section~\ref{sec:transfer} gives
\eqref{eq:dj}. Substitution of \eqref{eq:left-poly} proves
\eqref{eq:identification} on the left, and
Proposition~\ref{prop:left-ident} identifies the formal prediction.
The rescaled recursion in Appendix~\ref{app:degree}, specifically
\eqref{eq:int} applied to \eqref{eq:trace-coeff}, gives integrality.
The valuation \eqref{eq:valuation} shows $L_j(0)\ne0$. By
\eqref{eq:reciprocal} its leading coefficient is $(-1)^jL_j(0)$,
so the degree is exactly $j+2$.
\end{proof}

\begin{remark}[Residue convention]\label{rem:residue}
The identification above is independent of the residue formula in
\cite[(5-22)]{BEMN}. The sign in arXiv v4 conflicts with the table in
\cite[\S5.5]{BEMN} already at $(g,l)=(0,3)$. For $B=0$, $\xi=1$,
$m=0$ and $x=u^2-1$, two steps of \eqref{eq:recurrence} give
\[
 2uM_{1,2}(x)=
 \frac{27u^6+135u^5+297u^4+389u^3+360u^2+144u+24}{256u^3(u+1)^5}.
\]
The sign of the differential is fixed before taking the limit by
$z=a+mu^2$ and $(Z-Nw_0)\dd z=2uY(x)\dd u$.
Multiplication by $2(u^3/3-u)\dd u$ as in \cite[(5-24)]{BEMN}
gives residues $-3/16$ at $0$ and $3/64$ at $-1$.
Their sum $-9/64$ agrees with \eqref{eq:stable-coefficient}.
The multiplier $1/(2-2g-l)=-1$ in that version reverses this sign.
\end{remark}

\subsection{Duality including the constant}

Write $S_{\beta,M}(r)=H_\beta(r)+\sum_{j=1}^M d_j^-(\beta)r^{-3j/2}$.
A tilde on $S$ changes the signs of $r^{3/2}$ and the odd powers
of $r^{-3/2}$, leaving $r^3$, $\log r$ and the constant unchanged.

\begin{corollary}\label{cor:duality}
For every $\beta>0$ and every integer $M\ge0$,
\begin{align}
 \chi_\beta-\chi_{4/\beta}
   &=\left(\frac{b+b^{-1}}{12}-\frac34\right)\log b ,
     \label{eq:dualconstant}\\
 S_{\beta,M}(r)&=-\tfrac12\log b+
                  \widetilde S_{4/\beta,M}(b^{2/3}r).
     \label{eq:dualseries}
\end{align}
\end{corollary}
\begin{proof}
For $\Re s>2$ and $v>0$ put $W(s;v)=\sum_{m,n\ge0,\,m+n>0}(m+vn)^{-s}$
and $G(s)=\Gamma(s)\zeta(s)$. Inserting $t^s$ in the integral in
\eqref{eq:chi} gives $I_b(s)$, holomorphic for $\Re s>-2$ since the
numerator there is $O(t^4)$ at zero. Separating the axes in $W$ and
using the Mellin integral for the remaining terms gives
\[
 \Gamma(s)W(s;1/b)
 =b^s I_b(s)+bG(s-1)+(b^s+\tfrac12)G(s)+\tfrac1{12b}G(s+1).
\]
This continues $W$ to zero. There $G(s-1),G(s),G(s+1)$ have residues
$1/12,-1/2,1$ and constant terms
$(1-\gamma_{\rm E})/12-\zeta'(-1)$, $(\gamma_{\rm E}-\log(2\pi))/2$, $0$,
respectively. Multiplication by $1/\Gamma(s)=s+\gamma_{\rm E}s^2+O(s^3)$
gives $W(0;1/b)=2\kappa_\beta/3-1/2$ and the formula of \cite[(1-22)]{BN},
\[
 \chi_\beta=\partial_sW(0;1/b)+\tfrac12\log(2\pi)
    +\left[\tfrac{17}8-\tfrac{25}{24}(b+b^{-1})\right]\log2 .
\]
Differentiating $W(s;1/b)=b^sW(s;b)$ at zero proves \eqref{eq:dualconstant}.
Now $(4/\beta)b^2=\beta$, $-b\alpha_{4/\beta}=\alpha_\beta$ and
$\kappa_{4/\beta}=\kappa_\beta$. Together with
$d_j^-(4/\beta)=(-b)^j d_j^-(\beta)$ from \eqref{eq:reciprocal},
these identities prove \eqref{eq:dualseries}.
\end{proof}

The rescaling agrees with \cite[(6-2)]{BEMN}. For the formal probability
series the argument and prefactor in \cite[(1-24)]{BN} (arXiv v1) should read
$-b^{2/3}r$ and $b^{-1/2}$. The identity concerns the truncations,
with the sign change defined above.

\section{The right tail as an explosion probability}\label{prob:section}
For the right tail we work directly with the limiting distribution.
We write $s$ for the positive threshold and $w$ for the initial
value of the Riccati diffusion.

Let $h(s,w)$ be the probability of a finite explosion to $-\infty$ for
\begin{equation}\label{eq:original}
 \dd X_v=(s+v-X_v^2)\dd v+\frac2{\sqrt{\beta}}\dd B_v,\qquad X_0=w .
\end{equation}
The Riccati transform at spectral parameter $-s$ starts from
$+\infty$ for the Dirichlet condition. We call the limit
$w\to+\infty$ the \emph{entrance limit}. By
\cite[Theorems 1.1--1.2]{RRV} and \cite[Theorem 1.7(i)--(ii)]{BV},
the tail probability and backward operator are
\begin{equation}\label{eq:tail}
 1-F_\beta(s)=\lim_{w\to+\infty}h(s,w),\qquad
 \LL=\partial_s+(2/\beta)\partial_{ww}+(s-w^2)\partial_w .
\end{equation}
Write $\tau$ for the first explosion time. Almost surely either
$\tau<\infty$ and $X_v\to-\infty$ as $v\uparrow\tau$, or
$\tau=\infty$ and $X_v/\sqrt{s+v}\to1$ as $v\to\infty$
\cite[Theorem 1.7(i)]{BV}.

To approximate $h$ by a positive function $q$ we use this dichotomy
to prescribe its two terminal values. Since the probability at the
entrance is exponentially small, we estimate the relative residual
$\LL q/q$. An integrable bound uniform in $w$ controls its integral
even on paths with arbitrarily long lifetimes.

\begin{lemma}[Integrable relative residual]\label{prob:comparison}
Let $S>1$. Let $q>0$ be bounded and $C^{1,2}$ on $[S,\infty)\times\R$ and let
$g\ge0$ be integrable on $[S,\infty)$. Suppose that
\[
 q(r,w)=1\quad(w\le-2\sqrt r),\qquad
 \lim_{r\to\infty}\sup_{w\ge0}q(r,w)=0,\qquad
 |\LL q(r,w)|\le g(r)q(r,w).
\]
For $I(s)=\int_s^\infty g(r)\dd r$ and all $s\ge S$, $w\in\R$,
\begin{equation}\label{prob:relative}
 e^{-I(s)}q(s,w)\le h(s,w)\le e^{I(s)}q(s,w).
\end{equation}
If $q(s,+\infty)=\lim_{w\to+\infty}q(s,w)$ exists, the inequalities
also hold with $q(s,+\infty)$ and $1-F_\beta(s)$ in place of $q(s,w)$
and $h(s,w)$.
\end{lemma}
\begin{proof}
Write $R=\LL q/q$. Before explosion, It\^o's formula makes
\[
 q(s+v,X_v)\exp\!\left(-\int_0^v R(s+u,X_u)\dd u\right)
\]
a local martingale. Stop first on leaving $[-n,n]$ or at a fixed time
$T$. The stopped values are bounded by $\|q\|_\infty e^{I(s)}$,
so the stopped process is a true martingale.
Let $n\to\infty$. On $\{\tau\le T\}$ the path eventually stays
below $-2\sqrt{s+v}$, where $q=1$ and $R=0$. Thus the stopped value
converges to the lifetime value with terminal factor one. On paths
surviving past $T$ the localization eventually has no effect. Bounded
convergence preserves expectation $q(s,w)$. Now let $T\to\infty$.
On survival the stated path alternative gives $X_T\ge0$ eventually,
so the terminal $q$ tends to zero. A second bounded convergence gives
\[
 q(s,w)=\E_{s,w}\left[\exp\!\left(-\int_0^\tau R(s+u,X_u)\dd u\right)
                                      ;\ \tau<\infty\right].
\]
Bounding the exponential between $e^{-I(s)}$ and $e^{I(s)}$ proves
\eqref{prob:relative}. Taking $w\to+\infty$ uses \eqref{eq:tail}.
\end{proof}

\section{Local solutions and the right-tail constant}
\label{ker:section}
In the coordinate $z=w/\sqrt s$, the drift changes sign at $z=\pm1$.
At either root a displacement of order $s^{-1/4}$ in $w$ balances
diffusion and linear drift. We first describe the two positive kernels
on this scale, then match their tails to the outer solutions.

\subsection{Two kernels and their differentiated expansions}
For any fixed $\alpha>0$ put
\[
 \mathcal H_\alpha(x)=\int_0^\infty v^{\alpha-1}
       e^{-\beta(v^2/2+xv)}\dd v,
 \qquad J(x)=\sqrt{\frac\beta{2\pi}}
                \int_x^\infty e^{-\beta u^2/2}\dd u.
\]
Both kernels are strictly positive and smooth. Differentiation
under their defining integrals is permitted on each compact $x$ interval
by Gaussian domination. Integration by parts, with boundary term
$v^\alpha e^{-\beta(v^2/2+xv)}$ vanishing at both endpoints for every
$\alpha>0$, gives the exact identities
\begin{equation}\label{ker:odes}
 \frac2\beta \mathcal H_\alpha''-2x\mathcal H_\alpha'=2\alpha \mathcal H_\alpha,
 \qquad \frac2\beta J''+2xJ'=0,
 \qquad J(x)=\sqrt{\frac\beta{2\pi}}e^{-\beta x^2/2}\mathcal H_1(x).
\end{equation}
In particular $J(-\infty)=1$ and $J(+\infty)=0$. Define the leading
factors, at the indicated ends, by
\begin{align*}
 G_{\alpha,+}(x)&=\frac{\Gamma(\alpha)}{(\beta x)^\alpha}
       &&(x>0),\\
 G_{\alpha,-}(x)&=\sqrt{\frac{2\pi}\beta}
       (-x)^{\alpha-1}e^{\beta x^2/2}&&(x<0),\\
 G_J(x)&=\frac{e^{-\beta x^2/2}}{\sqrt{2\pi\beta}\,x}&&(x>0).
\end{align*}
Write $G_-=G_{b,-}$ and $G_+=G_{b,+}$ when no other shape parameter
is needed.

\begin{lemma}[Kernel estimates]
\label{ker:finite}
For every fixed pair of nonnegative integers $L,k$, each of the three
normalized kernels below minus its sum through $j=L$ has $k$th ordinary
derivative bounded by $C_{\beta,\alpha,L,k}|x|^{-2L-2-k}$ at its
indicated end. The expansions are
\begin{align}
 \frac{J(x)}{G_J(x)}&\sim
   \sum_{j\geq0}\frac{(-1)^j(2j-1)!!}{\beta^j}x^{-2j},
                                                 &&x\to+\infty,
                                                 \label{ker:Jseries}\\
 \frac{\mathcal H_\alpha(x)}{G_{\alpha,-}(x)}&\sim
   \sum_{j\geq0}\frac{\prod_{i=1}^{2j}(\alpha-i)}
                         {2^j j!\beta^j}x^{-2j},
                                                 &&x\to-\infty,
                                                 \label{ker:Hminus}\\
 \frac{\mathcal H_\alpha(x)}{G_{\alpha,+}(x)}&\sim
   \sum_{j\geq0}\frac{(-1)^j(\alpha)_{2j}}
                         {2^j j!\beta^j}x^{-2j},
                                                 &&x\to+\infty.
                                                 \label{ker:Hplus}
\end{align}
Here empty products and $(-1)!!$ are one, and $(\alpha)_j$ is the
rising product. The symbol $\sim$ means that the stated remainder bounds
hold for every fixed $L$ and $k$. The negative-end bounds hold for every
$\alpha>0$, including $0<\alpha<1$.
\end{lemma}
\begin{proof}
At $x=R>0$ the substitution $v=t/R$ reduces the normalized integral
to the gamma average of $e^{-u}$, $u=\beta t^2/(2R^2)$, with shape
$\alpha$ and rate $\beta$. Its Taylor remainder after degree $L$ is
$(-u)^{L+1}\int_0^1(1-v)^L e^{-vu}\dd v/L!$.
Its $k$th derivative in $R$ is bounded by $R^{-2L-2-k}$ times a polynomial
in $t$ for $R\ge1$. Gamma moments give \eqref{ker:Hplus}, and the
last identity in \eqref{ker:odes} gives \eqref{ker:Jseries}.

At $x=-R$ the normalized integral is the centered Gaussian average of
$(1+u/R)^{\alpha-1}{\bf1}_{u>-R}$ with variance $1/\beta$.
Take an even smooth cutoff $\theta(u/R)$ equal to one on $|u|\le R/2$
and supported on $|u|<3R/4$. On its support the Taylor remainder
through degree $2L+1$ is $(u/R)^{2L+2}$ times a smooth function of
$u/R$ with bounded derivatives. Thus its $k$th $R$ derivative is
bounded by $C |u|^{2L+2}R^{-2L-2-k}$. Odd moments vanish. Replacing the truncated even moments
by full Gaussian moments introduces an error $O(e^{-cR^2})$,
also after any fixed number of derivatives.
For the omitted integral return to $v=R+u>0$ \emph{before}
differentiation. Its integrand is proportional to
$R^{1-\alpha}v^{\alpha-1}e^{-\beta(v-R)^2/2}(1-\theta((v-R)/R))$.
Each fixed derivative preserves the integrable endpoint power
$v^{\alpha-1}$ times a polynomial bound in $v,R,R^{-1}$ on
$|v-R|\ge R/2$. Splitting at $v=R/2$ and $3R/2$ bounds its integral
by $C R^Ce^{-cR^2}$. This proves \eqref{ker:Hminus} for every $\alpha>0$.
\end{proof}
In particular $|\mathcal H'_\alpha/\mathcal H_\alpha|+|J'/J|\le C(1+|x|)$ by the
differentiated estimates, positivity on compacts and $J(-R)=1-J(R)$.

\subsection{Exact inner coordinates}
\label{ker:coordinates}
Set
\[
 \delta=s^{-3/4},\qquad\eps=\delta^2,\qquad z=w/\sqrt s,
 \qquad x_\sigma=s^{1/4}(w-\sigma\sqrt s)
                  =\frac{z-\sigma}{\delta},\qquad \sigma\in\{-1,1\}.
\]
At fixed $w$ the exact differentiation identities are
\begin{equation}\label{ker:chain}
 \delta_s=-\frac{3\delta}{4s},\qquad
 (x_\sigma)_s=\frac{x_\sigma}{4s}-\frac\sigma2s^{-1/4},\qquad
 \partial_w=s^{1/4}\partial_x,\qquad
 z_s=-\frac z{2s},\qquad \eps_s=-\frac{3\eps}{2s}.
\end{equation}
Let $\mathcal N_-=(2/\beta)\partial_{xx}+2x\partial_x$ and
$\mathcal N_+=(2/\beta)\partial_{xx}-2x\partial_x-\beta$. For a smooth
function $\phi(\delta,x)$ at the lower root, direct substitution into
$\LL=\partial_s+(2/\beta)\partial_{ww}+(s-w^2)\partial_w$ gives
\begin{equation}\label{ker:innerlower}
 s^{-1/2}\LL\phi
 =\mathcal N_-\phi+\delta(1/2-x^2)\phi_x
       +\delta^2\left(\frac x4\phi_x-\frac34\delta\phi_\delta\right).
\end{equation}
At the upper root remove the scalar prefactor
$\mathfrak b(s)=s^{-3\beta/8}e^{-2\beta s^{3/2}/3}$. Since
$\mathfrak b'/\mathfrak b=-\beta\sqrt s-3\beta/(8s)$, the same calculation gives
\begin{equation}\label{ker:innerupper}
 \frac{\LL(\mathfrak b\phi)}{\sqrt s\,\mathfrak b}
 =\mathcal N_+\phi-\delta(x^2+1/2)\phi_x
       +\delta^2\left(-\frac{3\beta}8\phi+\frac x4\phi_x
                         -\frac34\delta\phi_\delta\right).
\end{equation}
In both formulas $s-w^2=-2\sigma s^{1/4}x-s^{-1/2}x^2$.

\subsection{Leading connections determine the amplitude}
\label{ker:normalization}
At the lower root $J$ decreases from one to zero. Between the
roots we seek a factor $\exp(-\frac\beta2 s^{3/2}\mathcal S(z))$.
Vanishing of the highest power of $s$ in $\LL q/q$ requires
$\mathcal S'(\mathcal S'-(1-z^2))=0$. Taking the nonconstant branch
with $\mathcal S(-1)=0$ gives
\[
 \mathcal S(z)=z-z^3/3+2/3,\qquad \mathcal S(1)=4/3.
\]
Beyond the upper root we keep the phase constant. Solving for the
spatial factors, as verified below, gives five positive functions
\begin{align}
 q_0&=1,\qquad q_-=J(x_-),\nonumber\\
 q_B&=A_-s^{-3/4}\frac{(1-z)^{b-1}}{1+z}
   e^{-\frac\beta2s^{3/2}\mathcal S(z)},\qquad -1<z<1,
                                                    \label{ker:branches}\\
 q_+&=A_+s^{-3\beta/8}e^{-2\beta s^{3/2}/3}\mathcal H_b(x_+),\nonumber\\
 q_R&=C s^{-3\beta/4}e^{-2\beta s^{3/2}/3}
                 \left(\frac{z+1}{z-1}\right)^b,\qquad z>1.\nonumber
\end{align}
The powers of $s$ can be read off successively. Since
$J(-\infty)=1$, the constant lower branch fixes the multiplier of $J$.
At $z=-1+\delta x$, the factor $(1+z)^{-1}$ requires a prefactor
$\delta$ to match $G_J$. At $z=1+\delta x$ on the left, the resulting
$\delta(1-z)^{b-1}$ equals $\delta^b(-x)^{b-1}$. This gives the
power $\delta^b$ in $q_+$. On the right, $(z-1)^{-b}=\delta^{-b}x^{-b}$
requires the power $\delta^{2b}$ in $q_R$. Equating the constants in
the same order gives
\[
 2^{b-1}A_-=(2\pi\beta)^{-1/2},\qquad
 A_-/2=A_+\sqrt{2\pi/\beta},\qquad
 2^bC=A_+\Gamma(b)/\beta^b .
\]
Here we used Lemma~\ref{ker:finite} as $|x|\to\infty$ with
$\delta|x|^3\to0$. The normalization $J(-\infty)=1$ therefore
determines all three amplitudes, including $C=C_\beta$ at the entrance,
\begin{equation}\label{ker:constants}
 A_-=\frac{2^{1-b}}{\sqrt{2\pi\beta}},\quad
 A_+=\frac{2^{-b}}{2\pi},\quad C=\frac{\Gamma(b)}{2\pi(4\beta)^b}.
\end{equation}
For even $\beta$ we will recover this same $C_\beta$ from the
normalization of the finite Gaussian ensemble in
Lemma~\ref{lem:dual-limit}.

For the bulk and right branches define
\[
 \psi_B=\frac{b-1}{z-1}-\frac1{z+1},\qquad
 \psi_R=\frac b{z+1}-\frac b{z-1},\qquad
 \gamma_B=-\frac34,\qquad\gamma_R=-\frac{3\beta}4,
\]
\[
 W_B=z^2-1,\qquad W_R=1-z^2,\qquad
 T=\gamma-\frac z2\psi+\frac2\beta(\psi'+\psi^2),\qquad
 V=-\frac z2+\frac4\beta\psi.
\]
For either branch $q=q_B$ or $q_R$ and a smooth multiplier
$A(\eps,z)$ the exact conjugation is
\begin{equation}\label{ker:outer}
 \frac{\LL(qA)}{\sqrt s\,q}
 =WA_z+\eps\left\{TA+VA_z+\frac2\beta A_{zz}
                                  -\frac32\eps A_\eps\right\}.
\end{equation}
The coefficient of the first spatial derivative after conjugation is
$sW+(4/\beta)s^{-1/2}\psi$. Its action on $A$, combined with
$A_s=-(3\eps/(2s))A_\eps-(z/(2s))A_z$ and
$A_{ww}=s^{-1}A_{zz}$, gives all derivative terms in
\eqref{ker:outer}. For the zero-order term, direct differentiation
gives $\LL q/q=s^{-1}T$. On the right branch the terms of order
$\sqrt s$ cancel because $(1-z^2)\psi_R=\beta$. On the bulk branch the identities
\[
 \frac32\mathcal S-\frac z2\mathcal S'=z+1,
 \qquad (1-z^2)\psi_B=(2-b)z-b
\]
show that the terms of order
$\sqrt s$ cancel exactly. The only remaining terms are
$s^{-1}\{\gamma-z\psi/2+(2/\beta)(\psi'+\psi^2)\}$, as asserted.

\section{Polynomial corrections and rational transport}\label{sec:inner}
\subsection{The two polynomial recursions}\label{sec:root-recursions}
Near the lower and upper roots we correct $J$ and $\mathcal H_b$ by series
in $\delta$. Write $J_0=J$, $U_0=\mathcal H_b$, and put negative-index terms
equal to zero. Equating powers of $\delta$ in
\eqref{ker:innerlower}--\eqref{ker:innerupper} gives, for $n\ge1$,
\begin{align}
 \mathcal N_- J_n&=(x^2-1/2)J_{n-1}'-xJ_{n-2}'/4+3(n-2)J_{n-2}/4,
                                                        \label{eq:Jrec}\\
 \mathcal N_+ U_n&=(x^2+1/2)U_{n-1}'-xU_{n-2}'/4
               +(3\beta/8+3(n-2)/4)U_{n-2}.             \label{eq:Urec}
\end{align}
The $3(n-2)/4$ term follows from $\delta^3\partial_\delta$,
and will determine the normalization of the upper coefficients two
orders earlier.

\begin{lemma}[Lower recurrence]\label{lem:lower}
For each $n\ge1$ there is a unique polynomial $f_n$ such that
$J_n=f_nJ'$ solves \eqref{eq:Jrec} with $J_0=J$ and vanishes at
both infinities. Its degree is at most $3n-1$ and its parity is $n-1$.
\end{lemma}
\begin{proof}
Since $J''=-\beta xJ'$,
\[
 \mathcal N_-(qJ')=[(2/\beta)q''-2xq'-2q]J'.
\]
The polynomial operator in brackets has monomial diagonal
$-2(k+1)$, $k\ge0$, and is invertible. For a source $F$ write $q(x)=\sum_k u_k x^k$.
The coefficients are obtained in descending order from
\[
 u_k=\frac{k+2}{\beta}u_{k+2}-\frac{F_k}{2(k+1)}.
\]
The source at order one is $x^2-1/2$. At order two it is
$(x^2-1/2)(f_1'-\beta xf_1)-x/4$. For $n\ge3$ it is
\[
 (x^2-1/2)(f_{n-1}'-\beta xf_{n-1})
 -\frac x4(f_{n-2}'-\beta xf_{n-2})+\frac{3(n-2)}4f_{n-2}.
\]
Degree and parity follow by induction. Polynomial multiples of $J'$
vanish at both ends. The homogeneous solutions are linear combinations of $1$ and $J$,
and only the zero combination vanishes at both ends.
\end{proof}

For upper corrections set $E(P,Q)=P\mathcal H_b+Q\mathcal H_b'$. Direct use of $\mathcal N_+ \mathcal H_b=0$
gives the two polynomial maps
\begin{align*}
 \partial_x E(P,Q)&=E(P'+\beta bQ,\ P+Q'+\beta xQ),\\
 \mathcal N_+ E(P,Q)&=E((2/\beta)P''-2xP'+4bQ',\
                 (4/\beta)P'+(2/\beta)Q''+2xQ'+2Q).
\end{align*}
These pairs represent functions uniquely. A nontrivial relation would
make $\mathcal H_b'/\mathcal H_b$ rational, whereas it has orders $x$ and $x^{-1}$ at negative
and positive infinity respectively. These two orders cannot occur for a rational function.

The upper polynomial operator has the homogeneous solution $\mathcal H_b$.
The following lemma isolates the scalar compatibility condition for its range.
\begin{lemma}[Upper polynomial obstruction]\label{lem:module}
If $\deg A\le m-1$, $\deg B\le m$ for $m\ge1$, there are unique
polynomials $P,Q$ up to an additive constant in $P$, and a unique
scalar $\omega$, with
\[
 \mathcal N_+ E(P,Q)=E(A,B)-\omega \mathcal H_b,
 \qquad\deg P\le m-1,\quad\deg Q\le m.
\]
The obstruction is linear, vanishes on the image of $\mathcal N_+$, and sends
$\mathcal H_b$ to one. In the parity sector $A(-x)=(-1)^nA(x)$,
$B(-x)=(-1)^{n-1}B(x)$, it vanishes automatically for odd $n$.
\end{lemma}
\begin{proof}
Set coefficients beyond the degree bounds to zero. Descending in $k$
from $m$ to zero, we first solve for $p_k$ if $k>0$ and then for
$q_k$, where $p_k,q_k$ denote the monomial coefficients of $P,Q$.
\begin{align*}
 p_k&=\frac{(2/\beta)(k+2)(k+1)p_{k+2}+4b(k+1)q_{k+1}-A_k}{2k},\\
 q_k&=\frac{B_k-(4/\beta)(k+1)p_{k+1}
                         -(2/\beta)(k+2)(k+1)q_{k+2}}{2(k+1)}.
\end{align*}
Here $p_m=0$ automatically. The only remaining equation is the constant
$\mathcal H_b$ equation, with
\[
 \omega=A_0-(4/\beta)p_2-4b q_1.
\]
The constant $p_0$ is free. This proves all assertions, including the
kernel and cokernel dimensions. In odd parity the constant equation is
identically zero.
\end{proof}

\begin{lemma}[Delayed normalization]\label{lem:upper}
There is a unique sequence of upper profiles
$U_n=P_n^{\rm in}\mathcal H_b+Q_n^{\rm in}\mathcal H_b'$ solving \eqref{eq:Urec}, with
$U_0=\mathcal H_b$, polynomial parities $n,n-1$, and, for $n\ge1$, degrees at most
$3n-2,3n-1$. Every coefficient is in $\Q[\beta,\beta^{-1}]$.
The equations through order $n+2$ determine the profiles through order $n$.
\end{lemma}
\begin{proof}
At odd orders Lemma~\ref{lem:module} gives a unique solution of the
prescribed parity.
At an even order a compatible solution has a free scalar
$c_n^{\rm in}=P_n^{\rm in}(0)$. At order one the solution is
\[
 U_1=(\beta x/3)\mathcal H_b+(x^2/6-5/12-1/(3\beta))\mathcal H_b'.
\]
At order two the descending equations of Lemma~\ref{lem:module} give
$p_2=\beta(\beta-5)/48$ and $q_1=(-15\beta^2+54\beta+60)/(288\beta)$.
The constant term $A_0$ of the forcing is $(22\beta-5\beta^2)/48
=(4/\beta)p_2+4b q_1$, so a solution $U_2$ exists.

At even order $n\ge4$, changing the still-free $c_{n-2}^{\rm in}$ by $c$
changes $U_{n-2}$ by $c\mathcal H_b$ and $U_{n-1}$ by $cU_1$.
The order-$n$ forcing therefore changes by
\[
 c\{(x^2+1/2)U_1'-x\mathcal H_b'/4+(3\beta/8+3(n-2)/4)\mathcal H_b\}
     =c\mathcal N_+ U_2+\frac{3(n-2)c}{4}\mathcal H_b.
\]
Its obstruction has nonzero slope $3(n-2)/4$. Thus it uniquely fixes
$c_{n-2}^{\rm in}$. Order $n$ is now solvable and introduces only $c_n^{\rm in}$.
All divisions use nonzero integers and powers of $\beta$.

The argument also gives uniqueness without imposing parity.
If two polynomial hierarchies first differ at order $r\ge1$, their
differences at $r,r+1$ must be $c\mathcal H_b,cU_1+c'\mathcal H_b$, respectively.
The difference of the sources at $r+2$ is
$\mathcal N_+(cU_2+c'U_1)+3rc\mathcal H_b/4$. Applying the obstruction forces
$c=0$, a contradiction.

For the degree bounds, differentiation of $U_{n-1}$ gives polynomial degrees
at most $3n-4,3n-3$ for $n\ge2$. Multiplication by $x^2+1/2$
adds two, and the terms from $U_{n-2}$ obey the same bounds.
The descending equations preserve these bounds and the required
parities. The choice of $c_n^{\rm in}$ at order $n+2$ completes the
determination of the profiles through order $n$ for even $n$.
An odd order introduces no free scalar.
\end{proof}

\begin{lemma}[Finite inner norms]\label{lem:innernorm}
For all fixed nonnegative integers $n,k$,
\[
 |\partial_x^k(J_n/J)|+|\partial_x^k(U_n/\mathcal H_b)|
       \le C_{n,k,\beta}(1+|x|)^{\max(3n-k,0)}.
\]
Put $\ell=s^{3/20}$. Fix an integer $L\ge1$ and $c>0$. For all
sufficiently large $s$, both truncated profiles through order
$\delta^L$ are positive and comparable to their leading
profiles on $|x|\le c\ell$. Their logarithmic $x$ derivatives change by
$O(\delta\ell^2)$. Their relative generator residual is at most
$C_{\beta,L,c}\sqrt s\,\delta^{L+1}\ell^{3L+3}$, with the scalar
prefactor of \eqref{ker:innerupper} included at the upper root.
\end{lemma}
\begin{proof}
The polynomial degree bounds and Lemma~\ref{ker:finite} give the derivative inequality, first outside a fixed compact
set by expansions and then on that set by smoothness and positivity.
The ratios $\mathcal H_b'/\mathcal H_b$ and $J'/J$ have $k$th derivatives of order
$O((1+|x|)^{1-k})$, by the differentiated expansions and the quotient
rule. At the negative end for $J$ one uses $J(-x)=1-J(x)$.
Applying Leibniz's rule to $P+Q\mathcal H_b'/\mathcal H_b$ and $f_nJ'/J$ proves the bound.
Since $\delta\ell^3\to0$, the finite multiplier is
$1+O(\delta\ell^3)$ and stays above $1/2$. The derivative bound gives
the claimed logarithmic gradient.
Writing the exact inner operator as
$\mathcal A_0+\delta\mathcal A_1+\delta^2\mathcal A_2
 -(3/4)\delta^3\partial_\delta$, the uncancelled numerator is exactly
\begin{align*}
 &\delta^{L+1}\{\mathcal A_1\Psi_L+
              (\mathcal A_2-3(L-1)/4)\Psi_{L-1}\}\\
 &\hspace{25mm}+\delta^{L+2}(\mathcal A_2-3L/4)\Psi_L.
\end{align*}
Here $\Psi$ is either profile hierarchy and the $\mathcal A_i$ are the
operators displayed above. After dividing by the base profile, the
brackets have polynomial growth at most $3L+3$ and $3L+2$.
The original operator adds the factor $\sqrt s$. Division by the
positive finite multiplier proves the bound.
\end{proof}
\subsection{The rational recursion away from the roots}
\label{sec:algorithm}
The leading branches and their directly derived constants are given in
\eqref{ker:branches}--\eqref{ker:constants}. Use $\psi,\gamma,T,V,W$
from Section~\ref{ker:normalization}, and define
\[
 K_jP=(T-3j/2)P+VP'+(2/\beta)P''.
\]
Substitute $\sum_{j\ge0}\eps^jP_j(z)$ in \eqref{ker:outer}.
Equating the coefficient of $\eps^{j+1}$ to zero gives
$WP_{j+1}'=-K_jP_j$.

Integrating the transport equation for the next coefficient might
produce logarithms at either root. The following observation removes
both possible logarithms with a single constant.
\begin{proposition}[Normalization by residues]\label{prop:algorithm}
For either branch put $W=\varsigma(z^2-1)$, with $\varsigma=1$ for $B$ and
$\varsigma=-1$ for $R$. Start with $P_0=1$. Given $P_{n-1}$, let
$\widetilde P_n$ be the rational primitive, with value zero at infinity,
of $-K_{n-1}P_{n-1}/W$. Set
\begin{equation}\label{eq:algorithm}
 c_n=-\frac4{3n\varsigma}\Res_{z=1}\left(-\frac{K_n\widetilde P_n}{W}\right),
 \qquad P_n=\widetilde P_n+c_n.
\end{equation}
The algorithm is well-defined and terminates for every requested finite
order. Every $P_n$ has poles only at $\pm1$, of orders at most $2n$,
and is bounded at infinity. Its coefficients are Laurent polynomials
in $\beta$ with exponents in $[-2n,2n]$. For the right branch define
$e_n^+=c_n=P_n(\infty)$, and $e_0^+=1$.
\end{proposition}
\begin{proof}
The first forcing $-T/W$ has zero residues at both roots. This follows by
differentiating the two primitives normalized at infinity,
\begin{align*}
 B_1^0={}&-\frac{\beta-2}{4(z-1)}-\frac1{4(z+1)}
   +\frac{(\beta-4)(\beta-2)}{8\beta(z-1)^2}
   -\frac1{\beta(z+1)^2},\\
 R_1^0={}&\frac{\beta-2}{8(z+1)^2}+\frac{\beta+1}{4(z-1)}
   -\frac{\beta+2}{8(z-1)^2}+\frac{2\beta-1}{4(z+1)}.
\end{align*}
Suppose the algorithm has reached a provisional primitive
$\widetilde P_n$. Its next forcing is rational, with poles only at
$\pm1$, and is $O(z^{-2})$ at infinity since $T=O(1)$, $V=O(z)$,
and derivatives of a bounded rational function decay. Its two residues
sum to zero. Adding a constant $c$ changes that forcing by
\[
 -cT/W+(3nc/2)/W.
\]
The first term has zero residues. The second has residue
$3nc\varsigma/4$ at one. Formula~\eqref{eq:algorithm} therefore removes
both residues. The next rational primitive exists and is uniquely determined
by its value at infinity. Its pole orders increase
by at most two. This proves the induction and supplies a finite
algorithm. In partial fractions the primitive of $(z-\sigma)^{-p}$,
$p\ge2$, is $(z-\sigma)^{1-p}/(1-p)$. Only one more residue is needed.

The coefficients of $K_n$ have Laurent beta exponents in $[-1,1]$.
If $P_{n-1}$ has exponents in $[-2n+2,2n-2]$, its provisional
primitive has exponents in $[-2n+1,2n-1]$. The next forcing and
\eqref{eq:algorithm} enlarge this by at most one. Only nonzero
integer factors are divided by in rational integration and residue
normalization. This bound suffices for the polynomial identity in
Section~\ref{sec:bnbridge}.
\end{proof}

\subsection{Matching all Laurent coefficients}\label{sec:matching}
Our aim is to match every term of the local expansions from
Section~\ref{sec:root-recursions} with the corresponding term of
the rational functions in Proposition~\ref{prop:algorithm}.
Lemma~\ref{lem:ao-degree} bounds the powers of $x$ that can occur
after division by the leading outer branch. Lemma~\ref{lem:ao-rational}
then identifies the full Laurent series, including the regular part.

On each overlap the ratio of the corrected inner branch to the
leading outer branch is the inner series divided by $G_J$,
$G_-$ or $G_+$, respectively, times the corresponding factor
\begin{equation}\label{eq:ratiofactors}
 e^{-\beta\delta x^3/6}(1-\delta x/2)^{1-b},\qquad
 e^{-\beta\delta x^3/6}(1+\delta x/2),\qquad
 (1+\delta x/2)^{-b},
\end{equation}
in the order $x_->0$, $x_+<0$, $x_+>0$. These factors follow by
substitution in \eqref{ker:branches}. The series being divided are
$\sum_n\delta^n J_n$ at the lower root and $\sum_n\delta^n U_n$
at the upper root, with the scalar prefactors already canceled.

\begin{lemma}[Normalized degree cancellation]\label{lem:ao-degree}
On any of the three nontrivial overlaps, divide the formal corrected
inner branch by its leading outer branch. Write the resulting
coefficient expansions as
\[
 A(\delta,x)=\sum_{n\geq0}\delta^n a_n(x).
\]
Each $a_n$ is a formal Laurent series in $x^{-1}$ with exponents of $x$
bounded above and of parity $n$. Moreover,
\begin{equation}\label{eq:ao-degree}
 a_0=1+O(x^{-2}),\qquad \deg a_n\leq n-2\quad(n\geq1).
\end{equation}
Here $\deg$ denotes the largest exponent of $x$, with $\deg 0=-\infty$.
\end{lemma}
\begin{proof}
Use the exact ratio factors in \eqref{eq:ratiofactors}, the polynomial
inner coefficients, and the moment coefficients in
\eqref{ker:Jseries}--\eqref{ker:Hplus}. They give the initial bound
$\deg a_n\le 3n$ and the stated parity. Write $W=\varsigma(z^2-1)$ as in
Proposition~\ref{prop:algorithm} and set $z=\sigma+\delta x$. With
$\psi=\kappa/(\delta x)+\psi_{\rm an}(\delta x)$, exact change of variables
in \eqref{ker:outer} gives
\begin{equation}\label{eq:ao-localop}
 \frac W\delta\partial_x+\delta^2T+\delta V\partial_x
 +\frac2\beta\partial_{xx}-\frac34\delta^3\partial_\delta
 +\frac34\delta^2x\partial_x.
\end{equation}
The last term comes from differentiating $x=(z-\sigma)/\delta$ at fixed $z$. The coefficient at order zero is
\[
 O_0=\frac2\beta\partial_{xx}
 +\left(2\varsigma\sigma x+\frac{4\kappa}{\beta x}\right)\partial_x
 +\frac{2\kappa(\kappa-1)}{\beta x^2}.
\]
Its leading Laurent action on $x^r$ is $2\varsigma\sigma r x^r$.
The remaining terms lower degree by two. The exceptional term at
order one is $\varsigma x^2\partial_x$. All the other terms at order
$\delta^k$ have multiplication degree at most $k-2$ and derivative
coefficient degree at most $k-1$. The parameter derivative in
\eqref{eq:ao-localop} preserves $x$ degree and shifts the $\delta$
index by two.

Induct on $n$. Since $a_0-1$ has degree at most $-2$ and a derivative
annihilates its constant, the source in the equation for $a_1$ has
degree at most $-1$. For general $n$, the preceding degree bounds
show that its source has degree at most $n-2$. If $a_n$ had leading
exponent $r>n-2$, its coefficient under $O_0$ would be nonzero,
except possibly at $r=0$. For $n\geq2$, such an $r$ is positive.
For $n=1$, parity excludes zero. This proves the claim. Every
comparison uses finitely many moment coefficients and is justified
by Lemma~\ref{ker:finite}.
\end{proof}

The principal part at one root does not determine the regular terms
there, which also depend on the opposite pole. To match them we group
the inner powers by their order in $\eps$ 
and use the residue condition at the next order.
\begin{lemma}[Matching by regrading]\label{lem:ao-rational}
There are unique families of rational functions $P_j^B,P_j^R$, $j\geq0$, with
$P_0^B=P_0^R=1$, poles only at $z=\pm1$ of orders at most $2j$, and
finite limits at infinity, satisfying
\begin{equation}\label{eq:ao-transport}
 WP_j'+K_{j-1}P_{j-1}=0\qquad(j\geq1),
 \qquad P=P^B\ \hbox{or}\ P^R.
\end{equation}
Their complete Laurent expansions match the corresponding normalized
inner expansions at all three overlaps, including every regular
coefficient.
\end{lemma}
\begin{proof}
First construct a local Laurent family at any one overlap. Write
$a_n=\sum_r a_{n,r}x^r$ and put $t=z-\sigma=\delta x$,
$\eps=\delta^2$. Regrade
\[
 \delta^n x^r=\eps^j t^r,\qquad j=(n-r)/2.
\]
Parity makes $j$ an integer. Lemma~\ref{lem:ao-degree} makes
$j\geq1$ except for the leading constant $1$. The condition $n\geq0$
gives the finite principal part
\begin{equation}\label{eq:ao-localseries}
 P_j^{\rm loc}(t)=\sum_{r\geq-2j}a_{2j+r,r}t^r,
 \qquad P_0^{\rm loc}=1.
\end{equation}
In particular, the two terms that differentiate the scaling variables
in \eqref{eq:ao-localop} combine as
\[
 \left(-\tfrac34\delta^3\partial_\delta+
              \tfrac34\delta^2x\partial_x\right)\delta^nx^r
    =-\tfrac{3j}{2}\eps^{j+1}t^r.
\]
The remaining spatial derivatives use $\partial_x=\delta\partial_t$.
Thus exact conjugation and change of coordinates give
\begin{equation}\label{eq:ao-localtransport}
 (P_j^{\rm loc})'=-\frac{K_{j-1}P_{j-1}^{\rm loc}}W.
\end{equation}
These operations are locally finite. Before regrading, a fixed
$\delta$ coefficient is a product of finitely many Laurent series
with bounded largest exponent, so its coefficient at any specified
$x$ power is a finite sum. After regrading, a fixed $\eps$
coefficient has a finite principal part in $t$. Products at any
specified $t$ power again have only finitely many contributing terms.
Differentiation merely shifts these indices. Thus
\eqref{eq:ao-localtransport} is an identity of finite coefficient
computations. In particular its right side has zero residue at the
selected root, since a derivative of a Laurent series has no
$t^{-1}$ term.

Compare this series directly with the rational $P_j$ of
Proposition~\ref{prop:algorithm}. They agree at $j=0$. If they agree at
$j-1$, their derivatives at $j$ agree by \eqref{eq:ao-localtransport},
so their difference is a constant $c$. At the next order both derivative
series have zero residue. Their difference there equals
\[
 c(-T/W)+\frac{3jc}{2W}.
\]
The first term has zero residue by Proposition~\ref{prop:algorithm}.
At $z=\sigma$ the second has residue $3jc/(4\varsigma\sigma)$.
Hence $c=0$. This induction applies separately on each overlap and
identifies the full local expansions, including the regular part
coming from the opposite pole. One additional transport equation
settles the last constant of any finite truncation.
\end{proof}

The coefficient $e_j^+=P_j^R(\infty)$ is independent of the order
of truncation. The first step of \eqref{eq:algorithm} gives
$e_1^+=(-39\beta^2+18\beta-20)/(48\beta)$.

\section{Relative error in the right tail}\label{sec:finite}
The main errors on an overlap come from the cubic correction to
the phase and the double poles of the transport coefficients.
Balancing $\delta\ell^3$ and $\ell^{-2}$ gives the width
$\ell=\delta^{-1/5}=s^{3/20}$. Fix an integer $L\ge1$.
In the two root layers use the respective functions
\[
 \sum_{n=0}^L\delta^n J_n(x_-),\qquad
 A_+\mathfrak b(s)\sum_{n=0}^L\delta^n U_n(x_+).
\]
In each outer region $B,R$ multiply the leading branch in
\eqref{ker:branches} by $A_L=\sum_{j=0}^L\delta^{2j}P_j(z)$ with
the corresponding family $P_j$. Leave the constant branch unchanged.
Write
\[
 E_L=(\delta\ell^3)^{L+1}+\ell^{-2L-2}=2s^{-3(L+1)/10}.
\]

\begin{lemma}[Error on the overlaps]\label{lem:overlap}
Let $q_i,q_o$ be the truncated inner and outer branches on each
of the three overlaps
\[
 x=x_-\in[\ell,2\ell]\ (B),\qquad
 x=x_+\in[-2\ell,-\ell]\ (B),\qquad
 x=x_+\in[\ell,2\ell]\ (R),
\]
where the letter in parentheses specifies the outer branch.
For all sufficiently large $s$ both branches are positive and
\begin{equation}\label{eq:needed-match}
 |q_i/q_o-1|+\big|x\partial_x(q_i/q_o)\big|\le C E_L
 \qquad(\ell\le |x|\le2\ell),
\end{equation}
where $\partial_x$ holds $\delta$ fixed.
\end{lemma}
\begin{proof}
Lemma~\ref{lem:innernorm} gives positivity of $q_i$. Since
$|z-\sigma|=\delta |x|$ at the relevant root, the pole bounds of
Proposition~\ref{prop:algorithm} imply
\[
 |A_L-1|+|x\partial_x A_L|=O(\ell^{-2}).
\]
In particular $q_o$ is positive. Divide both functions by the leading
outer branch and compare their multipliers.

On the inner side use the ratios in \eqref{eq:ratiofactors} and
the differentiated expansions of Lemma~\ref{ker:finite}. For instance,
$\mathcal H_b'/G=(G'/G)(\mathcal H_b/G)+(\mathcal H_b/G)'$
for $G=G_-$ or $G_+$, and $G'/G$ grows at most linearly.
The same identity applies to $J$. After Taylor expansion
of the ratio factors through total $\delta$-degree $L$, the polynomial
multipliers at degree $n$ grow at most as $|x|^{3n}$ on the overlap,
also after $x\partial_x$. Expand the normalized kernels through
$D_*=L+\lceil3L/2\rceil+2$. Even after multiplication by these
polynomials the remainders are $O(|x|^{3L-2D_*-2})=O(|x|^{-2L-2})$,
including their Euler derivatives $x\partial_x$. This retains every
required exponent $n-2j$, since $n-2j\ge-2L$ for $0\le n,j\le L$.
Taylor's formula for the exponential of
$\delta x^3$ and the analytic factors in $\delta x$ bounds the
discarded products, also after $x\partial_x$, by
$C(\delta|x|^3)^{L+1}$.

The remaining terms at degree $n\le L$ are finite Laurent polynomials.
A monomial of outer index $j>L$ has size
$|\delta x|^n|x|^{-2j}\le |x|^{-2L-2}$. For $j\le L$ the coefficients
agree by Lemma~\ref{lem:ao-rational}, including the analytic terms from the opposite root.
Explicitly, in $\delta^{2j}P_j(\sigma+\delta x)$ keep the principal-part
terms of total $\delta$-degree at most $L$. For $2j\le L$ expand the
regular part through degree $L-2j$ in $\delta x$. Its error is
$O(\delta^{L+1}|x|^{L+1-2j})$. For $2j>L$ its entire regular part
is $O(\delta^{2j})$. Omitted principal terms have $\delta$-degree
at least $L+1$ and a negative $x$-power. All these estimates hold after
$x\partial_x$ by the same finite Taylor formula. The normalized multipliers and their Euler derivatives
therefore differ by $O(E_L)$. The bounds on $A_L$ give
\eqref{eq:needed-match} by the quotient rule.
\end{proof}

\begin{lemma}[Global approximation]\label{lem:ao-match}
There is $S=S(\beta,L)>1$ such that the five branches can be joined
to give a bounded positive $C^{1,2}$ function $q_L$ on
$[S,\infty)\times\R$ with
\begin{align}
 \sup_w|\LL q_L/q_L|&\le C_{\beta,L}\sqrt{s}\,E_L,\qquad
 q_L(s,+\infty)=Q_\beta(s)\sum_{j=0}^L e_j^+(\beta)\delta^{2j},
 \label{eq:ao-global}\\
 q_L(s,w)&=1\quad(w\le-2\sqrt{s}),\qquad
 \lim_{s\to\infty}\sup_{w\ge0}q_L(s,w)=0.\nonumber
\end{align}
\end{lemma}
\begin{proof}
Use the branches in the order $0,-,B,+,R$ of \eqref{ker:branches}. The four transition
intervals, in the same order, are
\[
 x_-\in[-2\ell,-\ell],\quad x_-\in[\ell,2\ell],\quad
 x_+\in[-2\ell,-\ell],\quad x_+\in[\ell,2\ell].
\]
Since $\delta\ell\to0$, these intervals are disjoint and ordered for
large $s$. Outside the transitions use the corresponding single branch. Lemma~\ref{lem:innernorm}
bounds the root residuals by $C\sqrt{s}(\delta\ell^3)^{L+1}$ and the
multipliers differ from one by $O(\delta\ell^3)$. In the outer regions
$d=\min(1,|z-1|,|z+1|)\ge\delta\ell$.
The pole bounds of Proposition~\ref{prop:algorithm} give
$A_L=1+O(\ell^{-2})$. By \eqref{ker:outer} the remaining residual in the scaled operator
before division by $A_L$ is $\delta^{2L+2}K_LP_L$.
The rational factor is bounded at infinity and its poles have orders
at most $2L+2$, giving $O(\ell^{-2L-2})$.

On a transition interval let $0\le\chi\le1$ vary smoothly from zero to one as a
fixed function of its affine coordinate, constant beyond the endpoints.
Set $q=(1-\chi)q_1+\chi q_2$ for the adjacent positive branches. The product
rule gives
\[
 \LL q=(1-\chi)\LL q_1+\chi\LL q_2+
                (q_2-q_1)\LL\chi+\frac4\beta\chi_w(q_2-q_1)_w.
\]
By \eqref{ker:chain} and $\ell_s/\ell=3/(20s)$,
$|\chi_w|\le Cs^{1/4}/\ell$, $|\chi_{ww}|\le C\sqrt{s}/\ell^2$,
$|\chi_s|\le C(s^{-1}+s^{-1/4}/\ell)$. Also $|s-w^2|\le Cs^{1/4}\ell$.
Together these bounds give $|\LL\chi|\le C\sqrt{s}$.
On each overlap of Lemma~\ref{lem:overlap} the kernel estimates and inner
norms imply $|(\log q_i)_w|\le Cs^{1/4}\ell$. Write $\varrho=q_i/q_o$.
Then $\varrho=1+O(E_L)$ and $\varrho_w=O(s^{1/4}E_L/\ell)$ by
\eqref{eq:needed-match}. Substituting $q_o=q_i/\varrho$ gives
\[
 |q_2-q_1|\le C q_i E_L,\qquad
 |(q_2-q_1)_w|\le C q_i s^{1/4}(\ell+\ell^{-1})E_L.
\]
On the remaining overlap $x_-\in[-2\ell,-\ell]$ let $q_i$ denote
the lower inner branch. Then $J-1$, the polynomial multiples of $J'$ and their first $x$ derivatives
are all $O(e^{-c\ell^2})$. Hence the same two estimates hold there
with $q_i$ comparable to one. Since $q$ is comparable to $q_i$ on each transition, $|\LL q|\le Cq\sqrt{s}\,E_L$ throughout.

The constant branch covers $w\le-2\sqrt{s}$ for large $s$. On the
selected bulk interval the phase polynomial
$\mathcal S(z)=z-z^3/3+2/3=(2-z)(z+1)^2/3$ gives a bound by a power of $s$
times $e^{-c\ell^2}$, and on $0\le z<1$ one has $\mathcal S(z)\ge2/3$.
The upper layer is bounded by a power of $s$ times
$e^{-2\beta s^{3/2}/3+C\ell^2}$, by Lemma~\ref{ker:finite}.
On the right the positive leading factor decreases in $z$ and its
left endpoint is at most $C Q_\beta(s)(\delta\ell)^{-b}$.
The lower profile is bounded and all selected multipliers are bounded.
These estimates give both global boundedness and uniform decay on
$w\ge0$. Smooth cutoffs preserve $C^{1,2}$. Taking $z\to+\infty$
in the right branch gives the entrance value in \eqref{eq:ao-global}.
\end{proof}

\begin{proof}[Proof of Theorem~\ref{thm:tails} for the right tail]
Given $M\ge0$, put $p=3(M+1)/2$ and $L=5M+9$. Then
$\sqrt s\, E_L=2s^{-p-1}$. The integral $I(s)$ in
Lemma~\ref{prob:comparison} is bounded by
$C_{\beta,L}\int_s^\infty u^{-p-1}\dd u=O_{\beta,M}(s^{-p})$.
Applying that lemma at the entrance to \eqref{eq:ao-global} gives
\[
 A_\beta^+(s)=(1+O_{\beta,M}(s^{-p}))\sum_{j=0}^L e_j^+s^{-3j/2}.
\]
Truncate at $M$ and expand the logarithm at one. This proves
\eqref{eq:main}. The first correction follows from
\eqref{eq:algorithm} and $d_1^+=e_1^+$.
The rational recursion is independent of $L$ and the coefficients
are unique by comparison at the first order of disagreement.
\end{proof}

\subsection{Two consequences for the coefficient comparison}\label{sec:count}
Section~\ref{sec:bnbridge} computes the coefficients for even $\beta$
using the mean density of particles. A bound on the powers of $\beta$
in $d_n^+$ will extend the identities to all $\beta>0$. To pass
from the integrated density to $1-F_\beta(s)$ we also estimate the
probability of multiple particles above $s$.

First, Proposition~\ref{prop:algorithm} bounds the Laurent exponents
of $e_n^+$ in $\beta$ by $[-2n,2n]$. By \eqref{eq:exponentiate},
\[
 d_n^+=e_n^+-\frac1n\sum_{j=1}^{n-1}j d_j^+ e_{n-j}^+ .
\]
Induction gives the same bounds for $d_n^+$.

Second, let $N_s$ count the soft-edge particles above $s$.
For every fixed $s$ and $k\ge1$,
\[
 \PP(N_s\ge k)=\PP(\Lambda_{k-1}<-s)
       =\PP_{s,+\infty}(\text{at least $k$ explosions with restart})
\]
by \cite[Theorem 1.2]{RRV}, or equivalently \cite[(4.3)]{BV}.
The strict inequality corresponds to the open interval $(s,\infty)$.
After an explosion at time $v$, the strong Markov property gives the
probability $1-F_\beta(s+v)\le1-F_\beta(s)$ of another explosion.
Consequently $\PP(N_s\ge k)\le(1-F_\beta(s))^k$. Summing over $k\ge2$
and using $1-F_\beta(s)\sim Q_\beta(s)$ from Theorem~\ref{thm:tails}
at $M=0$ gives, for all sufficiently large $s$,
\begin{equation}\label{lem:counts}
 0\le \E N_s-(1-F_\beta(s))
   =\sum_{k\ge2}\PP(N_s\ge k)
   \le\frac{(1-F_\beta(s))^2}{F_\beta(s)}
   =O(Q_\beta(s)^2).
\end{equation}
This error is smaller than $Q_\beta(s)s^{-A}$ for every fixed $A$
once $s$ is sufficiently large.

\section{The right-tail polynomials}\label{sec:bnbridge}

For even $\beta$ the finite-$N$ intensity is a $\beta$-dimensional
Gaussian integral. We use it twice. At infinity we identify the
coefficients of the loop equations with those of a shifted integral.
Its most singular terms at the edge are cumulants of a cubic statistic.
At the soft edge the characteristic function of the same statistic
appears in the limiting intensity. Comparing coefficients this way
requires no uniformity of the exterior expansion up to the edge.

\subsection{The loop equations at infinity}

We first specify the formal coefficients in \cite[Sections 2.1--2.5]{BN}
(arXiv v1).
Write $X=2/\beta$, $\hbar=1/N$ and let $a$ denote the position of the distinguished particle. For
even positive $\beta$ put
\[
 Z_N(a)=\int_{\R^{N-1}} e^{-\beta N\sum_i\lambda_i^2/4}
        |\Delta(\lambda)|^\beta \prod_i (a-\lambda_i)^\beta\dd\lambda ,
\]
where $\Delta$ is the Vandermonde. Up to a positive constant independent
of $a$, $e^{-\beta Na^2/4}Z_N(a)$ is the full one-point intensity. In
\cite[(2-1)]{BN} the integral is restricted to $(-\infty,a]^{N-1}$
and gives the density of the maximum after multiplication by the
appropriate Gaussian and normalization factors. We use the full
intensity and make the comparison with the maximum only after taking
the edge limit, by \eqref{lem:counts}.

Let $W_n$ be the joint cumulant of $T(x_j)=\sum_i(x_j-\lambda_i)^{-1}$
for the normalized integral, and set $\widehat W_n=\hbar^{2-n}W_n$. For now all
resolvents are formal series at infinity. Expand $T(x)$ in $x^{-1}$
before integrating, and divide out $a^{\beta(N-1)}$ in the insertion.
The normalizing series in $a^{-1}$ then has a nonzero constant term.
This order of operations avoids taking high moments of a resolvent
at a real pole.

The restriction to $(-\infty,a]^{N-1}$ makes no difference to these
formal coefficients. In fact, at fixed $N$ and even $\beta$, after
extracting any fixed inverse powers of the spectral variables, the
discarded integral is a Gaussian tail times polynomial factors. For
$a\to+\infty$ it is $O(e^{-c_{N,\beta}a^2})$ after decreasing
$c_{N,\beta}>0$, since at least one $\lambda_i>a$. The leading term
of the denominator after division by $a^{\beta(N-1)}$ is positive. For
general $\beta>0$ we use the formal equations of \cite{BN}. Equivalently,
expand each $(1-\lambda_i/a)^\beta$ by the binomial formula and
integrate by parts coefficientwise against the Gaussian ensemble.
This comparison at infinity makes no assertion about the error
at a fixed exterior point as $N$ grows.

Put $x=x_1$, $I=\{2,\ldots,n\}$, and write $\widehat W_n(x,I)$ for
$\widehat W_n(x,(x_i)_{i\in I})$, suppressing the insertion parameter. Square
brackets denote divided differences in the first spectral argument.
All other variables, including the insertion parameter $a$, stay fixed
even when a spectral node is set equal to $a$. The loop equations are
\begin{align}
 x \widehat W_n(x,I)={}&(1-\hbar)\mathbf1_{\{n=1\}}
 +\sum_{J\subseteq I} \widehat W_{1+|J|}(x,J)\widehat W_{n-|J|}(x,I\setminus J)
       +\hbar^2 \widehat W_{n+1}(x,x,I) \notag\\
 &+\hbar(1-X)\partial_x \widehat W_n(x,I)
       +2\hbar \widehat W_n[x,a](I)
       +X\sum_{i\in I}\widehat W_{n-1}[x,x_i,x_i](I\setminus\{i\}).
 \label{eq:bn-formal}
\end{align}
Here $f[x,a]=(f(x)-f(a))/(x-a)$ and $f[x,y,y]=\partial_y f[x,y]$.
This is the formal Gaussian specialization of
\cite[(2-2), (2-8)--(2-9), (2-13), (2-21)]{BN} with variance parameter
one and the normalization above.
Indeed, integrate by parts in $\lambda_i$ with test $(x-\lambda_i)^{-1}$
and formal source $\exp(\sum_{j\in I}\theta_j T(x_j))$. After summing
and dividing by $\beta/2$, the test and Vandermonde give
$T(x)^2+(1-X)T'(x)$, the confinement gives $-NxT(x)+N(N-1)$,
and the insertion gives $2T[x,a]$. Differentiating the source adds
$X\sum_{j\in I}\theta_j T[x,x_j,x_j]$. Divide by the source partition
function and extract $\prod_{j\in I}\theta_j$ to obtain
\eqref{eq:bn-formal} after rescaling. These integrations by parts
involve only Gaussian moments.

We need two orderings of the same calculation. One yields an exact
polynomial for each moment at finite $N$. The other yields rational
functions of the spectral variables at each order of $1/N$.

\paragraph{Total inverse degree.}
First divide \eqref{eq:bn-formal} by
$x$ and grade by total degree in $x^{-1},(x_i^{-1})_{i\in I},a^{-1}$.
Each coefficient on the right uses strictly smaller degrees of the
unknowns. The series for $n$ arguments is divisible by
$\prod_{i=1}^n x_i^{-1}$, so at a given degree there are only
finitely many possible $n$. Indeed, identifying arguments preserves total degree,
$\partial_x$ increases it by one, and a divided difference of order
$r$ increases it by $r$. For example, for $j\ge1$,
\[
 \frac{x^{-j}-a^{-j}}{x-a}
 =-\sum_{l=0}^{j-1} x^{-l-1}a^{-(j-l)}.
\]
The factor $x^{-1}$ supplies the strict increase even for $\widehat W_{n+1}$.
Consequently each coefficient is a polynomial in $\hbar,X$, determined
by a finite recursion independent of $N$. For even $\beta$ and $\hbar=1/N$
it is the exact coefficient of the normalized integral.

\paragraph{Order in the matrix size.}
Next write $\widehat W_n=\sum_{k\ge0} \hbar^k W_n^{[k]}$ coefficientwise.
The solution at $(n,k)=(1,0)$ is
$W_1^{[0]}(x)=(x-\sqrt{x^2-4})/2$, with the branch at infinity.
In every other equation move the two products containing
$W_1^{[0]}W_n^{[k]}$ to the left and divide by $\sqrt{x^2-4}$.
Every remaining factor has smaller $n+k$. This is the coefficient
recursion obtained by inserting \cite[(2-13)]{BN} into the loop
equations.\footnote{This specifies how to read the indices in
\cite[(2-15), (2-20)]{BN}. The insertion term uses $W_n(a,x_I)$.
The product indices in (2-20) are $k'$ and $k-k'$, with
$(J,k')=(\varnothing,0),(I,k)$ excluded.}
It gives rational functions in the coordinates
$x_j=z_j+z_j^{-1}$, $a=\alpha+\alpha^{-1}$, regular as germs at
infinity, with
\[
                    \deg_X W_n^{[k]}\le n+k-1.
\]
In fact a product has degrees adding to at most $n+k-1$, and the
two multipliers involving $X$ accompany a decrease of $k$ or $n$.
To see regularity also on the diagonals, use $u=1/z$, $v=1/\alpha$.
Then $x-a=(v-u)(1-uv)/(uv)$, so the apparent factor $v-u$ in a
denominator cancels in any divided difference of a regular germ.
The same argument applies to two spectral nodes, and
$1/\sqrt{x^2-4}=u/(1-u^2)$. Thus extraction in $\hbar$ in the
first grading and expansion at infinity in the second give the
same coefficients by uniqueness.

\paragraph{From density coefficients to tail coefficients.}
Set $x(z)=z+z^{-1}$ and evaluate the one-point differential
$\omega_1^{[k]}(\alpha;\alpha)=x'(\alpha)W_1^{[k]}(x(\alpha))$
at the insertion point $a=x(\alpha)$. For $t=s^{-3/2}$ write
\[
 D(t,X)=\sum_{m\ge1}D_m(X)t^m,\qquad
 R(t,X)=\sum_{m\ge1}R_m(X)t^m .
\]
With the corrections detailed below, the two formal prescriptions in
\cite[\S\S2.4--2.5, Lemma 2.1 and Proposition 2.2]{BN} become
\begin{align}
 D_m(X)&=-\frac{2}{3m}[(\alpha-1)^{-3m-1}]
            \omega_1^{[m+1]}(\alpha;\alpha),\label{eq:bn-density-extraction}\\
 D&=R+X\log\!\left(1+\tfrac34t+\tfrac34t^2\partial_t R\right).
 \label{eq:bn-density-tail}
\end{align}
Indeed, by \cite[(2-10)]{BN} the logarithmic derivative in $\alpha$
at order $N^{-m}$ is $\beta\omega_1^{[m+1]}$. Integration of the indicated pole gives its
coefficient times $-\beta/(3m)$. In the formal scaling
$\alpha-1\sim\sqrt{s}\,N^{-1/3}$ this contributes to the coefficient
of $t^m$, written $\beta D_m/2$. Here $a-2=(\alpha-1)^2/\alpha$ fixes the factor
$N^{-1/3}$ omitted just before \cite[Proposition 2.2]{BN}.
In the notation of \cite[Lemma 2.1 and Proposition 2.2]{BN},
$D_m=\breve R_m/(2^{p_m}3m)$. We use the Laurent coefficient in
\eqref{eq:bn-density-extraction} since the remainder printed in
\cite[(2-36)]{BN} allows a pole one order higher than the displayed
term. Lemma~\ref{lem:dual-coeff} proves the required pole bound.
For the second identity, formal differentiation with $t=s^{-3/2}$ gives
\[
 \frac{-\partial_s(Q_\beta e^{R/X})}{\beta\sqrt{s}\,Q_\beta}
 =e^{R/X}\left(1+\tfrac34 t+\tfrac34 t^2\partial_t R\right).
\]
Taking $X$ times the logarithm gives \eqref{eq:bn-density-tail}.
In the triangular sum of \cite[Proposition 2.2]{BN} one must allow
$m_i=0$. The logarithm sums over $\sum i m_i=m$ with $m_i\ge0$,
since a monomial can omit any given degree.
Equation~\eqref{eq:bn-density-tail} fixes $R_m$ from $D_m$ and earlier $R_j$. Thus $D_m,R_m\in\Q[X]$ have degree at
most $m+1$, since the coefficient of $t^i$ inside the logarithm has
degree at most $i$ by induction.

\subsection{The exterior integral and its leading poles}

For the two integral calculations fix an even positive integer $\beta$.
Write $\nu=4/\beta$ and $p_r(v)=\sum_{j=1}^\beta v_j^r$.
Let $\E_\beta$ denote expectation for the probability density proportional
to $|\Delta(v)|^\nu e^{-p_2(v)}$ and $\kappa_j$ the corresponding
cumulants.
\begin{lemma}\label{lem:dual-coeff}
For $m\ge1$ and every $X$, the pole order of
$\omega_1^{[m+1]}(\alpha;\alpha)$ at $\alpha=1$ is at most $3m+1$.
For even positive $\beta$,
\begin{equation}\label{eq:bn-cumulant-bridge}
        \frac{D_m(X)}{X}
         =\frac{(-1)^m\kappa_{2m}(p_3)}{3^{2m}(2m)!},
         \qquad X=2/\beta .
\end{equation}
\end{lemma}
\begin{proof}
To track normalization, let $\mathcal Z_{n,N}$ denote the Gaussian
integral in \eqref{eq:ensemble} with $n$ particles and the original
quadratic coefficient $\beta N/4$. Set
\[
 \mathfrak d=\frac{3\beta}{2}-1,\qquad
 \mathcal I_\beta=\int_{\R^\beta}|\Delta(v)|^\nu e^{-p_2(v)}\dd v .
\]
From the Gaussian integral representation of Desrosiers and Forrester
\cite[(7), (15), (17)--(18)]{DF} we obtain the exact identity
\begin{equation}\label{eq:bn-dual}
 \frac{Z_N(a)}{\mathcal Z_{N-1,N}}
 =\frac{2^{\beta(N-1)}(2N)^{\mathfrak d}}{\mathcal I_\beta}
 \int_{\R^\beta}|\Delta(u)|^\nu e^{-2Np_2(u)}
                  \prod_{j=1}^\beta(a/2+iu_j)^{N-1}\dd u .
\end{equation}

To check the normalization, set $x=a/2$ in their (17) and scale
their particles as $y_i=\sqrt{N/2}\,\lambda_i$. After removing
$e^{-\beta Nx^2}$ from the density, the two sides of
\eqref{eq:bn-dual} are proportional for real $a$. The left side
is monic of degree $\beta(N-1)$. By $v=\sqrt{2N}\,u$ the leading
coefficient of the integral is
$2^{-\beta(N-1)}(2N)^{-\mathfrak d}\mathcal I_\beta$, where
$\mathcal I_\beta=\Gamma_{\beta,\beta}$ in \cite[(15)]{DF}.
This fixes the prefactor and proves the identity for complex $a$
by polynomiality.

\paragraph{Expansion at infinity.}
We may translate all variables by the same complex number. With
the real differences fixed, the common center has an entire
integrand with Gaussian decay on horizontal lines, and the
Vandermonde is constant in this coordinate. Absolute integrability
before and after translation follows from the Gaussian decay.
Put $\zeta=1/\alpha$ and substitute $u_j=i\zeta/2+v_j/\sqrt N$.
For $0<|\zeta|<1$ this gives
\begin{align*}
 Z_N(\zeta+\zeta^{-1})&=B_N(2\zeta)^{-\beta(N-1)}
                e^{\beta N\zeta^2/2}G_N(\zeta),\\
 G_N(\zeta)&=\int_{\R^\beta}|\Delta(v)|^\nu
       e^{-2p_2(v)-2i\zeta\sqrt N p_1(v)}
       \prod_j(1+2i\zeta v_j/\sqrt N)^{N-1}\dd v ,
\end{align*}
where $B_N$ is independent of $\zeta$. Put $\tau=N^{-1/2}$,
$\mathfrak h=2(1-\zeta^2)$ and $c_r=(-1)^{r+1}(2i\zeta)^r/r$. We use only
Taylor coefficients at $\zeta=0$. The integrand of $G_N$ becomes
\[
 |\Delta(v)|^\nu e^{-\mathfrak h p_2(v)}
 \prod_j(1+2i\zeta\tau v_j)^{-1}
 \exp\!\left(\sum_{r\ge3}c_r\tau^{r-2}p_r(v)\right).
\]
Indeed expand $N\log(1+2i\zeta\tau v_j)$ formally. The linear term
cancels the factor involving $\sqrt N$, and the quadratic term
changes the Gaussian to the one with parameter $\mathfrak h$.

For clarity, first truncate in $\zeta$ at an arbitrary degree.
For fixed $N$ differentiation of the original integral is legitimate
near zero by Gaussian domination. In the rewritten expression each
coefficient is a polynomial in $\tau$ integrated against the fixed
Gaussian weight at $\mathfrak h=2$. Thus the substitution $\tau=N^{-1/2}$ is
exact coefficientwise. Odd powers of $\tau$ vanish after integration
by $v\mapsto-v$. The constant in $\zeta$ is
$2^{-\mathfrak d}\mathcal I_\beta$, independent of $\tau$, so the same polynomial
property holds for the logarithm after separating its constant.

Conversely, at fixed $\tau$-degree only finitely many terms outside
the Gaussian contribute. For a homogeneous polynomial $P$ of degree
$2l$ we have
\[
 \int_{\R^\beta}P(v)|\Delta(v)|^\nu e^{-\mathfrak h p_2(v)}\dd v
   =\mathfrak h^{-\mathfrak d-l}\int_{\R^\beta}P(v)|\Delta(v)|^\nu e^{-p_2(v)}\dd v .
\]
This holds for positive $\mathfrak h$ by scaling and for $\Re \mathfrak h>0$ by
analytic continuation. Its Taylor series near $\zeta=0$ therefore
reproduces the first calculation. Dividing by the leading term
$\mathcal I_\beta \mathfrak h^{-\mathfrak d}$ shows that
\[
 g_m(\alpha)=[\tau^{2m}]\log G_N(1/\alpha),\qquad m\ge1,
\]
is rational in $\zeta$ with possible poles only at $\zeta=\pm1$.
The bracket refers to the formal expansion just constructed.

We claim that
\begin{equation}\label{eq:bn-formal-bridge}
       \partial_\alpha g_m(\alpha)=
                \beta\omega_1^{[m+1]}(\alpha;\alpha).
\end{equation}
Differentiate the polynomial insertion, with
$\partial_\alpha=-\zeta^2\partial_\zeta$. As a germ at $\zeta=0$,
\[
 \partial_\alpha\log Z_N(x(\alpha))
   =\beta x'(\alpha) W_1(a)
   =\beta N x'(\alpha)\widehat W_1(a).
\]
Indeed $(a-\lambda_i)^{-1}$ cancels one factor of the insertion.
Substitution of $x=a$ in the formal resolvent is legitimate here
because $a^{-1}=\zeta/(1+\zeta^2)$ has order one. At each fixed
$\zeta$-degree only finitely many total inverse degrees contribute.
The first grading of \eqref{eq:bn-formal} thus gives a finite Laurent
polynomial in $N$ on the right. The translated integral gives another
on the left, with the prefactors of $G_N$ contributing only at
orders $N$ and $1$. They agree for every integer $N\ge2$.
Comparing $N^{-m}$ selects $\tau^{2m}$ in $\log G_N$ and
$\hbar^{m+1}$ in $\widehat W_1$. This proves
\eqref{eq:bn-formal-bridge} at infinity, hence as a rational identity.
In particular any apparent extra pole on $\alpha>1$ is removable.

\paragraph{The most singular coefficient.}
A term with $k_r$ phase factors $c_rp_r$ and amplitude
degree $L$ at order $N^{-m}$ satisfies
\[
 \sum_{r\ge3}(r-2)k_r+L=2m,\qquad
 \tfrac12\Big(\sum_{r\ge3}r k_r+L\Big)=m+\sum_{r\ge3}k_r\le 3m .
\]
The second quantity is the exponent of $\mathfrak h^{-1}$ after dividing by
the leading integral. Equality requires $2m$ cubic factors alone.
This grading adds under products, so the coefficient at the highest
possible pole in the logarithm uses only these factors. More explicitly,
the part of $g_m$ with denominator $\mathfrak h^{3m}$ is
$c_3^{2m} \mathfrak h^{-3m}\kappa_{2m}(p_3)/(2m)!$ by the formal identity
\[
 \log\!\left(\sum_{l\ge0}\frac{\E_\beta[p_3^l]}{l!}y^l\right)
       =\sum_{l\ge1}\frac{\kappa_l(p_3)}{l!}y^l .
\]
This identity uses moments only. The cubic statistic has no finite
exponential moment at a nonzero real argument, as is seen by taking
one coordinate to infinity with the appropriate sign while keeping
the others in disjoint bounded intervals. Since
$c_3\mathfrak h^{-3/2}\sim-i/(3(\alpha-1)^{3/2})$ as $\alpha\downarrow1$,
the coefficient of $(\alpha-1)^{-3m}$ in $g_m$ is the right side
of \eqref{eq:bn-cumulant-bridge}. Differentiation multiplies this
coefficient by $-3m$ and increases the pole order by one.
Equations \eqref{eq:bn-formal-bridge} and \eqref{eq:bn-density-extraction}
therefore give \eqref{eq:bn-cumulant-bridge}. This argument also bounds
the pole order of $\omega_1^{[m+1]}$ by $3m+1$ for all $X$, since
each higher pole coefficient is polynomial in $X$ and vanishes at
$X=2/\beta$ for every even positive $\beta$.
\end{proof}

\subsection{The edge limit of the same integral}

The integral below is a translated and rescaled version of the
Kontsevich integral of Desrosiers and Forrester
\cite[Corollary 9 and the proof of Proposition 13]{DF}. We derive the limit here to establish
convergence of the mean measures and track the normalization.
Forrester \cite[(5.14) and accompanying text]{F} corrects the
extra factor $1/2$ in the large-$s$ formula of
\cite[Corollary 14]{DF}. The calculation below gives the corrected
constant independently of the diffusion.

\begin{lemma}\label{lem:dual-limit}
For even positive $\beta$ the mean measure of the soft-edge
particles $-\Lambda_j$ has, on $s>0$, the density
\begin{equation}\label{eq:bn-airy-fourier}
 \rho_\beta(s)=\beta C_\beta s^{1/2-3\beta/4}e^{-2\beta s^{3/2}/3}
                 \E_\beta e^{-ip_3/(3s^{3/4})}.
\end{equation}
\end{lemma}
\begin{proof}
Now set $a=2+sN^{-2/3}$ directly in \eqref{eq:bn-dual}. Write
$\eta=N^{-1/3}$, $z_0=-i/2$ and $\varphi(z)=2z^2+4iz-\log(iz)$,
and recall $\mathfrak d=3\beta/2-1$.
Translate $u_j=z_j+ia/2$ with $z_j=z_0+\eta(w_j-ic)$,
$c>0$. Here $iz_j$ lies in the open right half-plane, where we
use the branch of the logarithm real on the positive axis.
The intensity in the $s$ coordinate is
\[
 N^{1/3}e^{-\beta Na^2/4}\,\frac{Z_N(a)}{\mathcal Z_{N,N}}
 = A_N K_N(s),
 \qquad
 A_N=N^{1/3}\frac{\mathcal Z_{N-1,N}}{\mathcal Z_{N,N}}\,
      \frac{e^{-bN}(2N)^{\mathfrak d} N^{-2\mathfrak d/3}}{\mathcal I_\beta},
\]
where
\[
 K_N(s)=e^{\beta s^2/(4N^{1/3})}
 \int_{\R^\beta}|\Delta(w)|^\nu
 \prod_{j=1}^{\beta}\left(\frac{z_0}{z_j}
 e^{-N[\varphi(z_j)-\varphi(z_0)]-2is(w_j-ic)}\right)\dd w .
\]
In fact the Jacobian and Vandermonde give $N^{-2\mathfrak d/3}$.
Since $iz_0=1/2$ and $\varphi(z_0)=3/2+\log2$, the power
$2^{\beta(N-1)}$ in \eqref{eq:bn-dual} cancels with the constant
from the insertion at $z_0$. The scalar factor $e^{\beta Na^2/4}$ after translation
contributes $\beta sN^{1/3}$ to the exponent at first order.
This cancels $-2i\beta sN^{1/3}z_0$. The amplitude $z_0/z_j$
comes from the power $N-1$ and has modulus
at most one. With $q_0=1/2+c\eta$ and real $y$,
\[
 \Re[\varphi(-iq_0+y)-\varphi(-iq_0)]
       \ge (2-1/(2q_0^2))y^2,\quad
 N\eta^2(2-1/(2q_0^2))=\frac{8c(1+c\eta)}{(1+2c\eta)^2}
 \ge \frac{8c}{(1+2c)^2}.
\]
Also $N[\varphi(-iq_0)-\varphi(z_0)]=O_c(1)$ since $\varphi'(z_0)=\varphi''(z_0)=0$.
These bounds give a Gaussian majorant times $|\Delta(w)|^\nu$
uniformly on compact real $s$ intervals. Hence $K_N\to K$ locally
uniformly, with limiting exponent $z^3/3-sz$ per coordinate,
$z=2i(w-ic)$, since $\varphi'''(z_0)=16i$.

For each $s>0$ we can choose $2c=\sqrt{s}$, since $K_N$ is independent
of $c$. Writing $z=\sqrt{s}+is^{-1/4}v$ changes the exponent to
$-2s^{3/2}/3-v^2-iv^3/(3s^{3/4})$. The Jacobian and Vandermonde give
\[
 K(s)=k_\beta s^{1/2-3\beta/4} e^{-2\beta s^{3/2}/3}
               \E_\beta e^{-ip_3/(3s^{3/4})},\qquad k_\beta>0 .
\]
Here $k_\beta=2^{-2\mathfrak d}\mathcal I_\beta$ since $w=s^{-1/4}v/2$.
To evaluate the remaining factor, the same Gaussian integral
as in Lemma~\ref{lem:matching} gives
\[
 \frac{\mathcal Z_{N-1,N}}{\mathcal Z_{N,N}}
   =\frac{(bN)^{1/2+b(N-1)}}{\sqrt{2\pi}}\,
                   \frac{\Gamma(1+b)}{\Gamma(1+bN)} .
\]
Stirling's formula and $1+\mathfrak d=3b$ now yield
\[
 A_N\longrightarrow A_*=
 \frac{2^{\mathfrak d}\Gamma(1+b)}{2\pi b^b\mathcal I_\beta},
 \qquad A_*k_\beta=\beta C_\beta .
\]
Thus for every even positive $\beta$ the finite-$N$ normalization
recovers precisely the constant $C_\beta$ found by matching the
diffusion solutions in \eqref{ker:constants}.
Local uniform convergence and Lemma~\ref{lem:compact} show that
$\E\sum_{j\ge0} f(-\Lambda_j)=\int f(s)A_*K(s)\dd s$ for every
continuous compactly supported $f$. Thus the limiting mean measure
has density $A_*K$, giving \eqref{eq:bn-airy-fourier} for $s>0$.
The characteristic function is real by symmetry and tends to one.
Monotone convergence with continuous compactly supported tests
increasing to $\mathbf1_{(s,\infty)}$ in the limiting measure gives
$\E N_s=\int_s^\infty\rho_\beta(u)\dd u$. This integral is finite
by \eqref{eq:bn-airy-fourier}, since the characteristic function
has modulus at most one.
\end{proof}

\subsection{From the intensity to the tail}

\begin{proof}[Proof of Theorem~\ref{thm:polynomial} for the right tail]
First take $\beta$ even and put $t=s^{-3/2}$. For fixed real $r$ we use the endpoint estimate
\begin{equation}\label{eq:bn-endpoint}
 \int_s^\infty u^r e^{-2\beta u^{3/2}/3}\dd u
 \sim \beta^{-1}s^{r-1/2}e^{-2\beta s^{3/2}/3}.
\end{equation}
With $v=\sqrt{s}(u-s)$ the normalized integrand tends to
$e^{-\beta v}$ and is bounded by $(1+v)^{\max(r,0)}e^{-\beta v}$
for $s\ge1$ by convexity.

Taylor expansion of the characteristic function through degree
$2M+1$ in $s^{-3/4}$ has vanishing odd terms and remainder at most
\[
 \frac{\E_\beta|p_3|^{2M+2}}{3^{2M+2}(2M+2)!}\,t^{M+1}.
\]
Its logarithmic coefficients are consequently the cumulants in
\eqref{eq:bn-cumulant-bridge}. By \eqref{eq:bn-density-tail} the
negative derivative of the explicit approximant
$Q_\beta(s)\exp(\sum_{m=1}^M R_m(X)t^m/X)$ agrees with
\eqref{eq:bn-airy-fourier} up to $O(\sqrt{s}\,Q_\beta(s)t^{M+1})$.
Equation~\eqref{eq:bn-endpoint} integrates this error to
$O(Q_\beta(s)t^{M+1})$. By \eqref{lem:counts}, replacing
$\E N_s$ by $1-F_\beta(s)$ changes the result by $O(Q_\beta(s)^2)$. Uniqueness therefore gives
$d_m^+=R_m(X)/X$ for even positive $\beta$. In particular, the first
term in the logarithm of the normalized density contributes $-\kappa_2(p_3)/18$ to $d_1^+$,
while integration contributes the additional $-3/4$ in
\eqref{eq:bn-density-tail}. As a check, integration by parts in the
dual Gaussian measure with field $v_i^{r-1}\prod_{l\in J}p_l$ gives,
for integer $r\ge1$, $p_J=\prod_{l\in J}p_l$ and $p_0=\beta$,
\begin{align*}
 2\E_\beta[p_r p_J]={}&(r-1)(1-X)\E_\beta[p_{r-2}p_J]
 + X\sum_{a=0}^{r-2}\E_\beta[p_ap_{r-2-a}p_J]\\
 &+\sum_{l\in J}l\,\E_\beta[p_{r+l-2}p_{J\setminus\{l\}}].
\end{align*}
Here $J$ is a list of positive integers and the right side of the first line vanishes
for $r=1$. The total degree decreases by two, and at $r=3$, $J=(3)$
this gives $\kappa_2(p_3)=3(5X^2-27X+39)/(4X)$.
Hence $R_1(X)=(-5X^2+9X-39)/24$, as in \cite[(1-18)]{BN}.

Finally the independent Laurent bound in Section~\ref{sec:count}
makes $\beta^{2m}(d_m^+-\beta R_m(2/\beta)/2)$ a polynomial of
degree at most $4m$. It vanishes at every even positive integer,
hence identically. Equation~\eqref{eq:exponentiate} gives the
ordinary coefficients for every $\beta>0$. This proves the statements
about $R_j$ in Theorem~\ref{thm:polynomial}.
\end{proof}

Evaluating \eqref{eq:bn-cumulant-bridge} and \eqref{eq:bn-density-tail}
by the power-sum recursion at $j+2$ distinct even values of $\beta$
and interpolating $R_j$ in $X=2/\beta$ gives
\begin{align*}
 24R_1(X)&=-39+9X-5X^2,\\
 64R_2(X)&=180-95X+55X^2,\\
 4608R_3(X)&=-41433+34938X-23325X^2+3240X^3-1105X^4,\\
 2048R_4(X)&=80736-93607X+73938X^2-22530X^3+7943X^4 .
\end{align*}

The first three polynomials agree with \cite[(1-18)--(1-20)]{BN}.
Appendix~\ref{app:airy} explains the missing top powers in $R_2$ and $R_4$.
It proves that $[X^{j+1}]R_j$ vanishes exactly when $j$ is even.
Appendix~\ref{app:sign} extends the residue calculation in Remark~\ref{rem:residue}
to all stable terms, and Appendix~\ref{app:gaussian} gives a polynomial proof of
\eqref{eq:bn-dual}.

\appendix

\section{Integrality and exact degree on the left}\label{app:degree}
We return to the polynomial $L_j$ of Section~\ref{sec:coeff}.
After a change of scale the recursion preserves integer coefficients.
To exclude cancellation of the leading term we compute the exact
power of two dividing the constant coefficient and use reciprocity.
\subsection{Integrality}
In the edge recursion replace each argument $x_i$ by $4t_i$.
The series $s(t)=\sqrt{1+4t}$ belongs to $1+2t\mathbb Z[[t]]$, as is
seen from the binomial coefficients. Write $C(t)=1/s(t)$.
By \eqref{eq:bases}, $4\mathcal J_0(4t)$ and $16K_0(4t,4v)$ have integral coefficients.
Indeed $4\mathcal J_0(4t)=(C(t)-1)/(2t)+C(t)^2$, and
$(s(t)+s(v))/2$ is an integral unit. We claim that
\begin{equation}\label{eq:int}
 2^{5j+2k}M_{k,j}(4t_1,\ldots,4t_k)
       \in\mathbb Z[\xi,B][[t_1,\ldots,t_k]] .
\end{equation}
The first two summands use just the powers $2^2$ and $2^4$ above.
On rescaled integral inputs, $\mathcal T_0$ introduces at most the
denominator $2^3$ from the first difference and $\mathcal R_0^{-1}$,
and differentiation at most $2^2$. The third divided difference in
$\mathcal D_0$ introduces a factor $4^3$ in the denominator and
$\mathcal R_0^{-1}$ another $2$. The three terms at order $j-1$ therefore
introduce denominators dividing $2^3,2^5,2^7$, respectively, precisely
the changes in the exponent $5j+2k$.
This proves \eqref{eq:int} by induction. The derivative in
\eqref{eq:trace-coeff} introduces at most a further factor $2^2$ in the denominator, so $2^{5j+4}V_j(0)$ has coefficients in $\mathbb Z[\xi,B]$ and $L_j\in\mathbb Z[X]$.

\subsection{Nonvanishing at the extreme degrees}
We prove the sharper formula
\begin{equation}\label{eq:valuation}
               \nu_2(L_j(0))=\mathrm{wt}_2(j+1)\qquad(j\ge1),
\end{equation}
where $\nu_2$ is the exponent of two, $\nu_2(0)=+\infty$ and
$\mathrm{wt}_2(n)$ counts ones in the binary expansion of $n$.
Consequently reciprocity gives exact degree $j+2$.
The point of the valuation is that the recursion contains many
terms of opposite sign. Modulo a suitable power of two all paired
products disappear and the remaining coefficients obey Pascal's rule.

Set $B=0$, $\xi=1$. The formal series $\sum_j M_{k,j}h^j$
factorizes as a product of $k$ copies of the one-variable series.
Indeed the pair and insertion terms disappear, and the product
solves \eqref{eq:raw} formally if the one-variable series solves its
$k=1$ equation. Uniqueness follows from \eqref{eq:recurrence}.
Put $A_n(t)=2^{5n+2}M_{1,n}(4t)$ at this specialization and define
\[
 D_n=A_n'+\sum_{i=0}^n A_i A_{n-i},\qquad
 A_0=(C-1)/(2t)+C^2.
\]
Here the prime differentiates $t$. Scaling the one-variable equation gives
\begin{equation}\label{eq:aval}
 A_{n+1}=\frac{sD_n-C D_n(0)}t,\qquad L_j(0)=D_j(0).
\end{equation}
Write $a_{n,k}=[t^k]A_n$, $s_i=[t^i]s$, $C_i=[t^i]C$, and
$w(u)=\mathrm{wt}_2(u)$. We prove simultaneously for $n\ge1$ that
\begin{align}
 \nu_2(a_{n,k})&\ge w(2n+k+1)\qquad(k\ge0),\label{eq:bits}\\
 2^{-w(2n+2d)}a_{n,2d-1}&\equiv
             \binom{n+d-1}{n}\pmod2\qquad(d\ge1). \label{eq:bitpar}
\end{align}
We use $w(i+j)\le w(i)+w(j)$, with equality precisely when there
are no binary carries. The factorial valuation formula gives
$\nu_2(C_i)=w(i)$ since $C_i=(-1)^i\binom{2i}{i}$, and
$s_i=C_i/(1-2i)$ gives the same valuation.

For $n=1$ substitution in \eqref{eq:aval} gives
\[
 A_1=\frac{s^3+3s-16+15C-3C^3}{16t^3},\qquad
 a_{1,k}=C_p\,\frac{-3(p-2)(p-1)^2}{2(2p-3)(2p-1)},\quad p=k+3 .
\]
The latter identity follows from $[t^p]C^3=(2p+1)C_p$ and the
binomial expansion of $s^3$. The rational factor has nonnegative
valuation. For $k=2d-1$ the index is $p=2d+2$ and
$\nu_2(a_{1,2d-1})=w(2d+2)+\nu_2(d)$. The normalized residue is
therefore $d\bmod 2$, as required in \eqref{eq:bitpar}.

For $n\ge2$, use $2sA_0=(1-s)/t+s'$ to obtain from \eqref{eq:aval}
\begin{align}
 a_{n,k}={}&(k+2)a_{n-1,k+2}
 +(k+1)\sum_{i=1}^{k+2}s_i a_{n-1,k+2-i}
 -C_{k+1}D_{n-1}(0)\notag\\
 &+[t^{k+1}]\,s\sum_{i=1}^{n-2} A_i A_{n-1-i} . \label{eq:bits-rec}
\end{align}
Put $P=2n+k+1$. In the last line the valuations in a monomial of
degrees $l,u,v$ from the three factors add to at least
$w(l)+w(2i+u+1)+w(2(n-1-i)+v+1)\ge w(P)$.
Terms paired by interchanging the two $A$ factors gain a further
factor two. For a fixed point of this interchange the two positive
binary arguments coincide, forcing a carry. Hence the last line
vanishes modulo $2^{w(P)+1}$. The same reasoning for the products
in $D_{n-1}(0)$, using $A_0(0)=0$, shows that
$D_{n-1}(0)\equiv a_{n-1,1}\pmod{2^{w(2n)+1}}$.
These facts and subadditivity on the first line give \eqref{eq:bits}.

For $k=2d-1$ the sum with multiplier $k+1$ drops out after division
by $2^{w(P)}$ and reduction modulo two. The first term gives
$\binom{n+d-1}{n-1}$ by induction. The third term contributes one
precisely when $2d+2n$ involves no carries, by \eqref{eq:bitpar} at
$d=1$ for $n-1$. This indicator equals $\binom{n+d}{n}$ modulo two
by the factorial valuation formula. Pascal's rule now gives
\eqref{eq:bitpar}. Finally the same product argument shows
$D_j(0)\equiv a_{j,1}\pmod{2^{w(2j+2)+1}}$. Taking $d=1$ proves
\eqref{eq:valuation}.
\section{Sign of the stable residue formula}\label{app:sign}
We compare the coefficient in \eqref{eq:stable-coefficient} with the finite residues of
Borot, Eynard, Majumdar and Nadal \cite[(5-22)]{BEMN}. We use their
primitive (5-24) and the convention $\Res_{u=0}\dd u/u=1$.
Work at $m=0$, put $x=u^2-1$, and set
\[
 f_j(x)=M_{2,j}(x,x)+\xi M'_{1,j}(x),\qquad
 \Omega_j(u)=2uM_{1,j+1}(u^2-1)
       =\frac{u^2 f_j(u^2-1)-V_j(0)}{u^2-1}.
\]
The last equality follows from \eqref{eq:recurrence} and \eqref{eq:trace-coeff}. The sign of the
one-form is fixed by $W_1(z)\dd z$ in \cite[(3-39)]{BEMN}.
Indeed $z=a+mu^2$ and $Y=m(Z-Nw_0)$, so at finite $m$ the coefficient
of $h^{j+1}$ in the centered mean differential is
$2u M_{1,j+1}(u^2-1)\dd u$. To compare coordinates, the map in \cite[(5-1), (5-4)]{BEMN}
is $z=a+g_{\rm w}(q-1)^2/q$, where $g_{\rm w}$ denotes the parameter $g$ of
Section~\ref{sec:ward}. At $q=1+\sqrt{\varepsilon}\,\sigma$
with $\varepsilon=(2-a)/2$ we have
$u=\sigma\sqrt{g_{\rm w}\varepsilon/(qm)}\to\sigma$ and
$\partial_\sigma u\to1$ locally near $\sigma=1$.
For $2g+l=j+2$, we read the one-point scaling in \cite[(5-19)]{BEMN}
as a statement about the pulled-back differential, including $\dd q=\sqrt{\varepsilon}\,\dd\sigma$.
It removes the factor $\varepsilon^{-3(j+1)/2}$, since $\widehat\gamma\widehat M_+=1$ in their notation.
Our $h^{j+1}$ supplies $N^{-j-1}m^{-3(j+1)/2}$.
As $\varepsilon/m\to1$, the limiting differential is therefore
$[B^g\xi^l]\Omega_j(u)\dd u$ as a germ near $u=1$. As a check,
$2u\mathcal J_0(u^2-1)=1/(2u)-1/(u+1)$, as in \cite[(5-8)]{BEMN}.

\begin{lemma}\label{lem:stable-sign}
For $j\ge1$ and $\phi(u)=2(u^3/3-u)$,
\[
 \sum_{p\in\{0,-1\}}\Res_{u=p}\phi(u)\Omega_j(u)\dd u
       =\frac43 V_j(0).
\]
\end{lemma}
\begin{proof}
In the variables $u_i=\sqrt{1+x_i}$ all $M_{k,j}$ are rational,
with possible denominator factors $u_i$, $1+u_i$, $u_i+u_l$.
This holds in \eqref{eq:bases} and is preserved by differentiation,
diagonal restriction and \eqref{eq:ops}. In the divided differences
the apparent factors $u_i-1$ and $u_i-u_l$ cancel by regularity
at coincident nodes on the positive sheet, hence as polynomial
factors. In particular $\Omega_j$ has no other finite poles.

We give the decay estimate needed to evaluate the residue at infinity.
Take $r$ arguments in $|x_i-R|\le cR$ and the others in $|x_i|\le c$,
where $R$ is large and $0<c<1$ is fixed. Uniformly on these disks,
\[
 M_{k,j}=O(R^{-r}),\qquad
 M_{k,j}=O(R^{-k-1/2})\quad\text{if }r=k\ge1,\ j\ge1 .
\]
To prove this, induct on $k+2j$, allowing a slightly larger $c<1$
on the right. For $r=0$ use holomorphy on the unit polydisk. By symmetry
take the first argument large. The two explicit kernels in
\eqref{eq:bases} are $O(R^{-1})$ for $\mathcal J_0$ and
$O(R^{-2})$ or $O(R^{-3/2})$ for $K_0$ according as its second
argument is large or small. If all arguments are large and $j>0$,
the remaining factor supplies the extra $R^{-1/2}$ or is zero.
For $\mathcal T_0 f$ the two multipliers of $f(x),f(0)$ are
$O(R^{-1/2}),O(R^{-3/2})$. A derivative at a large node gains
$R^{-1}$ by Cauchy's formula, and a large diagonal counts as two
large arguments. These bounds give $O(R^{-r-1/2})$ for both
$\mathcal T_0$ terms.

For $\mathcal D_0 f$ take separate circles enclosing the small and
large nodes, of radii $c'$ and $c'R$ about $0$ and $R$ with
$c<c'<1$. Their integrals sum to the divided difference.
After factoring out $R^{-1}$ for each remaining large argument, $f$ is
$O(1)$ on the small circle and $O(R^{-1})$ on the large one.
On the latter, all four denominator factors in \eqref{eq:ops}
are of order $R$, giving $O(R^{-7/2})$ including the contour
length and the prefactor. On the small circle the result is
$O(R^{-3/2-2e})$, where $e=1$ if the second node is large and
$e=0$ otherwise. This completes the induction.

In particular $f_j(u^2-1)=O(u^{-5})$ for $j\ge1$, using Cauchy's
formula once more. Along the positive axis, hence as a Laurent
expansion at infinity by rationality,
\[
 \phi(u)\Omega_j(u)
   =-\tfrac23 V_j(0)u+\tfrac43 V_j(0)u^{-1}+O(u^{-2}).
\]
The sum of the finite residues is the coefficient of $u^{-1}$.
\end{proof}

By \eqref{eq:left-poly}--\eqref{eq:stable-coefficient} the multiplier of this residue sum must therefore be $1/j$ for $j=2g+l-2>0$. The factor $1/(2-2g-l)$
printed in \cite[(5-22)]{BEMN} would reverse this sign.

\section{A polynomial proof of the Gaussian integral identity}\label{app:gaussian}
For even $\beta>0$ let $b=\beta/2$, $\nu=4/\beta$, $N\ge2$.
Let $\lambda$ and $u$ have respective densities proportional to
\[
 |\Delta(\lambda)|^\beta e^{-bN\sum_{i=1}^{N-1}\lambda_i^2/2},
 \qquad |\Delta(u)|^\nu e^{-2N\sum_{j=1}^\beta u_j^2}.
\]
In this notation \eqref{eq:bn-dual}, derived from
\cite[(7), (15), (17)--(18)]{DF}, reads
\begin{equation}\label{eq:polynomial}
 \E_\lambda\prod_{i=1}^{N-1}(a-\lambda_i)^\beta
 =\E_u\prod_{j=1}^\beta(a+2iu_j)^{N-1},\qquad a\in\mathbb C .
\end{equation}
\begin{proof}
For symmetric polynomials in any number of variables define
\[
 \mathfrak D_\gamma=\sum_i\partial_i^2+
          \gamma\sum_{i<k}\frac{\partial_i-\partial_k}{x_i-x_k}.
\]
This operator lowers total degree by two, as the differences of
derivatives are divisible by the denominators. For expectation with
density proportional to $|\Delta(x)|^\gamma e^{-\sum x_i^2/(2t)}$,
$\gamma,t>0$, integration by parts gives
$\E\mathfrak D_\gamma f=t^{-1}\E\sum_i x_i\partial_i f$.
The collision terms are integrable for $\gamma>0$ and the boundary
flux vanishes. Iteration on homogeneous components and symmetry
under $x\mapsto-x$ therefore give
\[
 \E f=(e^{t\mathfrak D_\gamma/2} f)(0),
\]
a terminating series. For
$P(\lambda,y)=\prod_{i=1}^{N-1}\prod_{j=1}^\beta(y_j-\lambda_i)$
and $r_{ij}=(y_j-\lambda_i)^{-1}$ one obtains
\[
 \frac{\mathfrak D_\beta^\lambda P}{P}
 =2\sum_i\sum_{j<l}r_{ij}r_{il}
    -\beta\sum_j\sum_{i<k}r_{ij}r_{kj}
 =-b\,\frac{\mathfrak D_\nu^y P}{P}.
\]
After clearing denominators this is a polynomial identity. Since
the two operators commute, averaging in $\lambda$ with $t=1/(bN)$
gives $e^{-\mathfrak D_\nu^y/(2N)}\prod_j y_j^{N-1}$.
Evaluate at $y_j=a$ for every $j$. The substitution $y_j=a+2iu_j$
multiplies the operator by $(2i)^2$ when differentiating in $u$.
The same expectation formula with $t=1/(4N)$ gives the right side
of \eqref{eq:polynomial}. Factoring out $2^{\beta(N-1)}$ and
normalizing the dual Gaussian by $v=\sqrt{2N}\,u$ gives \eqref{eq:bn-dual},
since $|\Delta(u)|^\nu\dd u$ is homogeneous of degree $3\beta-2$.
\end{proof}

\section{The top coefficient of the right polynomials}\label{app:airy}
The missing cubic term in $R_2$ illustrates a parity rule.
We derive it from the transport equation after the identification in
Section~\ref{sec:bnbridge}. All series here are formal. Extracting a
coefficient at $b=0$ does not require uniformity as $\beta\downarrow0$.

Define $f(t)$ by the two formal solutions of Airy's equation
\[
 y_\pm(E)=E^{-1/4}\exp\!\left(\pm\frac{2E^{3/2}}{3u}\right)
                 f(\mp uE^{-3/2}),\qquad u^2y_\pm''=Ey_\pm,\quad E>0.
\]
Substitution of the decaying solution gives the usual Airy
coefficients $f(t)=\sum_{n\ge0} f_nt^n$ with
\[
 f_0=1,\qquad f_n=-\frac{(6n-5)(6n-1)}{48n}f_{n-1}\quad(n\ge1).
\]
\begin{proposition}\label{prop:airy-degree}
For $j\ge1$,
\[
 [X^{j+1}]R_j(X)=(1-(-1)^j)[t^j]\log f(t).
\]
Consequently $\deg R_j=j+1$ for odd $j$ and $\deg R_j\le j$ for even $j$.
\end{proposition}
\begin{proof}
Write $b=\beta/2$, $z=w/\sqrt s$ and $\eps=s^{-3/2}=bu$.
For the rational functions of Proposition~\ref{prop:algorithm} on the right branch put
\[
 U(z,u;b)=\left(\frac{z+1}{z-1}\right)^b
            \sum_{j\ge0} b^j P_j^R(z)u^j,\qquad z>1 .
\]
In $\LL(Q_\beta U)/(\sqrt{s}\,Q_\beta)$ the scalar contributes
$Q_\beta'/(\sqrt{s}\,Q_\beta)=-2b-3b\eps/2$. Also
$u_s=-3u/(2s)$ and $z_s=-z/(2s)$ at fixed $w$. Hence
\eqref{ker:outer} with the spatial factor restored becomes
\begin{equation}\label{eq:airy-transport}
 (1-z^2)U_z+uU_{zz}
    =2bU+bu\left(\frac{3b}{2}U+\frac z2U_z+\frac32uU_u\right).
\end{equation}
At infinity in $z$, \eqref{eq:identification} gives
\[
 \log U(\infty,u;b)=\sum_{j\ge1} b^{j+1}R_j(1/b)u^j .
\]
The bound $\deg R_j\le j+1$ from Theorem~\ref{thm:polynomial} proves regularity at $b=0$ there.
The same holds at every $z>1$. Proceed by induction in $u$-degree,
starting with the spatial factor. If the coefficient of $u^j$ had
a pole in $b$, its most singular coefficient would have zero $z$
derivative by \eqref{eq:airy-transport}, hence would be constant.
It vanishes at infinity, a contradiction. By Proposition~\ref{prop:algorithm} each $P_j^R$ is a
finite Laurent polynomial in $b$ with rational coefficients bounded
at infinity in $z$.

At $b=0$ the same induction shows that $U$ is independent of $z$.
Denote it by $A(u)$, so that $[u^j]\log A=[X^{j+1}]R_j$.
Writing $Y=[b]U$, the coefficient of $b$ in \eqref{eq:airy-transport}
gives
\[
 Y_z=\left(2A+\tfrac32 u^2 A'\right)r(z,1;u),\qquad
 (E-z^2)r+u r_z=1.
\]
The last equation defines a unique formal series with rational
coefficients in $z$, starting with $(E-z^2)^{-1}$.
The spatial factor is a unit in the $b$ expansion. Dividing it
out shows that $b^jP_j^R$ is regular at $b=0$. Thus
$Y-A\log((z+1)/(z-1))$ is rational in $z$ coefficientwise, and
its derivative has zero residue. It follows that $\Res_{z=1}Y_z=-A$. Put
$\mu_k(E)=-2\Res_{z=\sqrt E}z^k r(z,E;u)$ and $B(u)=\mu_0(1)$.
Taking the residue gives
\begin{equation}\label{eq:airy-A}
 (A+\tfrac34u^2 A')B=A .
\end{equation}

\paragraph{Evaluation of the residue.}
The scaling $z=\sqrt E\,v$ gives
$\mu_0(E)=E^{-1/2}B(uE^{-3/2})$, with $B(0)=1$.
Applying $(E-z^2)+u\partial_z$ to $r_z+2zr_E+u r_{EE}$
gives $2zr-2zr+2u r_E-2u r_E=0$. The operator has zero kernel
on formal power series, so
\[
 r_z+2zr_E+u r_{EE}=0 .
\]
Take residues in this identity and its product with $z$. We may
differentiate a residue in $E$ using a fixed small circle locally.
Together with the equation for $r$, this yields
\[
 2\mu_1'+u\mu_0''=0,\qquad
 -\mu_0+2\mu_2'+u\mu_1''=0,\qquad \mu_2=E\mu_0 ,
\]
where primes now differentiate $E$. Eliminating $\mu_1,\mu_2$ gives
$u^2\mu_0'''=4E\mu_0'+2\mu_0$.
The product $y_-y_+$ solves this same equation by differentiation.
It has the same scaling and leading term as $\mu_0$. These data give
uniqueness since $4E\partial_E+2$ multiplies the coefficient of
$u^jE^{-(1+3j)/2}$ by $-6j$. Hence $\mu_0=y_-y_+$.

The Wronskian $y_-y_+'-y_-'y_+$ is independent of $E$. Substituting
the formal solutions gives $2/u$ plus terms proportional to
$u^{j-1}E^{-3j/2}$ for $j\ge1$. Independence of $E$ forces all
these higher coefficients to vanish.
Thus $\partial_E\log(y_-/y_+)=-2/(u\mu_0)$.
Putting $t=uE^{-3/2}$ and substituting the leading exponential gives
\[
 \frac34 t^2\frac{d}{dt}\log\frac{f(t)}{f(-t)}
       =\frac1{B(t)}-1 .
\]
By \eqref{eq:airy-A} and the unit constant terms, $A(t)=f(t)/f(-t)$.

Finally, write $-u y_-'/y_-=\sqrt E\sum_{n\ge0}c_n t^n$.
The Riccati equation gives $c_0=1$, $c_1=1/4$ and
\[
 2c_n=\frac{4-3n}{2}c_{n-1}-\sum_{i=1}^{n-1}c_i c_{n-i}
 \qquad(n\ge2).
\]
All terms on the right have sign $(-1)^{n-1}$ by induction.
Since $c_{j+1}=(3j/2)[t^j]\log f$, the odd coefficients in
$\log A$ are nonzero.
\end{proof}
\begingroup\small
\let\originalbibliography\thebibliography
\renewcommand{\thebibliography}[1]{\originalbibliography{#1}%
  \addcontentsline{toc}{section}{\refname}%
  \setlength{\itemsep}{2pt}\setlength{\parskip}{0pt}%
  \rightskip=0pt plus 2em\relax\interlinepenalty=10000\relax}

\endgroup
\end{document}